\documentclass[11pt, reqno]{amsart}

\usepackage[utf8]{inputenc}
\usepackage[T1]{fontenc}
\usepackage[english]{babel}
\usepackage{amsmath, amsthm, amssymb, mathtools}
\usepackage[hmarginratio=1:1]{geometry}
\usepackage{enumitem}
\usepackage{array}
\usepackage{tikz}
\usepackage[hyphens]{url}
\usepackage[hidelinks]{hyperref}

\newcommand{\R}{\mathbb{R}}
\newcommand{\N}{\mathbb{N}}
\newcommand{\Z}{\mathbb{Z}}
\newcommand{\C}{\mathbb{C}}
\newcommand{\dd}{\mathrm{d}}
\newcommand{\HH}{\mathcal{H}}
\newcommand{\cS}{\mathcal{S}}

\newtheorem{theorem}{Theorem}[section]
\newtheorem{lemma}[theorem]{Lemma}
\newtheorem{proposition}[theorem]{Proposition}
\newtheorem{corollary}[theorem]{Corollary}
\theoremstyle{remark}

\numberwithin{equation}{section}
\begin{document}

\title[Exact eigenvalue counts for the disk II]{Exact eigenvalue counts for the disk II:\\ Neumann boundary conditions}

\author{Matthias Baur}
\address{Institute of Analysis, Dynamics and Modeling, Department of Mathematics, University of Stuttgart, Pfaffenwaldring 57, 70569 Stuttgart, Germany}
\email{matthias.baur@mathematik.uni-stuttgart.de}


\begin{abstract}
In the first part of this work, we established exact Weyl formulas for the eigenvalue counting function of the Dirichlet Laplacian on the disk and its counterpart with a constant magnetic field. Here we prove structurally similar formulas for Neumann boundary conditions. The Neumann case of P\'olya's conjecture for the disk is an immediate consequence. The proofs require new ingredients, since the zero
curves which govern the Neumann formulas are not monotone.
\end{abstract}

\maketitle

\section{Introduction and main results}

This paper is a sequel to \cite{Baur}.

\subsection{Dirichlet and Neumann Laplacians and P\'olya's conjecture}\label{sec:intro_setting}

 For a bounded domain $\Omega\subset\R^2$ with Lipschitz boundary, the Dirichlet Laplacian
and the Neumann Laplacian on $\Omega$ are the self-adjoint operators in $L^2(\Omega)$ associated with the quadratic form
$\int_\Omega|\nabla u|^2\,\dd x$ with form domain $H_0^1(\Omega)$ and $H^1(\Omega)$, respectively. Both operators have compact
resolvent. We denote the eigenvalues of the Dirichlet Laplacian by $0<\lambda_1(\Omega)\le\lambda_2(\Omega)\le ...$ and those of
the Neumann Laplacian by $0=\mu_1(\Omega)<\mu_2(\Omega)\le\mu_3(\Omega)\le ...$, in both cases repeated according to multiplicity.
Weyl's law \cite{Weyl} says that in both cases the number of eigenvalues which do not exceed $\lambda$ is
\begin{align*}
    \frac{|\Omega|}{4\pi}\lambda(1+o(1)), \qquad \lambda\to\infty.
\end{align*}
P\'olya conjectured that for every $\lambda>0$ the leading term $\frac{|\Omega|}{4\pi}\lambda$ is an upper bound for this number in the
Dirichlet case and a lower bound in the Neumann case. Equivalently,
\begin{align}
\lambda_n(\Omega)&\ge\frac{4\pi n}{|\Omega|},\qquad n\in\N,\label{eq:polyaD}\\
\mu_{n+1}(\Omega)&\le\frac{4\pi n}{|\Omega|},\qquad n\in\N .\label{eq:polyaN}
\end{align}
Both inequalities are known for domains which tile the plane \cite{Polya,Kellner}. For the disk, both inequalities were first proved by Filonov, Levitin, Polterovich and Sher \cite{FLPS}. Their proof
of the Neumann inequality \eqref{eq:polyaN} for the disk is analytic for large values of the spectral parameter and relies on a rigorous computer-assisted argument on the remaining bounded interval. A proof of \eqref{eq:polyaN} which avoids computer assistance was recently announced in \cite{Li}.

\subsection{Exact counting formulas for the Dirichlet problem on the disk}\label{sec:intro_dirichlet}

Let $D_R\subset\R^2$ denote the open disk of radius $R>0$ centred at the origin. In \cite{Baur} it was shown that for the Dirichlet
Laplacian on $D_R$, Weyl's law holds as an identity. To state it, let $J_\nu$ be the Bessel function of the first kind of order
$\nu$, and for $t\in\R$ let $\lfloor t\rfloor=\max\{k\in\Z:k\le t\}$ and $\{t\}=t-\lfloor t\rfloor$. Then for any $\lambda>0$
\begin{equation}\label{eq:weylD}
\#\{n\in\N:\lambda_n(D_R)\le\lambda\}=\sum_{m=1}^{\infty}\Bigl(\bigl\lfloor\nu_m(R\sqrt\lambda)\bigr\rfloor+m\Bigr) =\frac{|D_R|}{4\pi}\lambda-\sum_{m=1}^{\infty}\bigl\{\nu_m(R\sqrt\lambda)\bigr\},
\end{equation}
where $\nu_1(x)>\nu_2(x)>...$ are the zeros of the function $\nu\mapsto J_\nu(x)$, see \cite[Theorem~1.1]{Baur}. The identity \eqref{eq:weylD} is the zero-field limit of a formula for the
Dirichlet realization $H_B^{D_R}$ of the magnetic Laplacian with constant magnetic field $B>0$. If $\lambda_n(D_R,B)$ denotes its
eigenvalues and $\phi=BR^2/2$ is the normalized flux through $D_R$, then for every $j\in\N$
\begin{equation}\label{eq:landauD}
\#\{n\in\N:\lambda_n(D_R,B)\le(2j+1)B\}=\sum_{m=1}^{j}\Bigl(\bigl\lfloor\alpha_m^{(j)}(\phi)\bigr\rfloor+m\Bigr)
=j\phi-\sum_{m=1}^{j}\bigl\{\alpha_m^{(j)}(\phi)\bigr\},
\end{equation}
where $\alpha_1^{(j)}(z)>...>\alpha_j^{(j)}(z)$ are the zeros of the Laguerre polynomial $L_j^{(\alpha)}(z)$ with respect to its
parameter $\alpha$, see \cite[Theorem~1.3]{Baur}.

Both identities have the same origin. By separation of variables, the eigenvalues in question correspond to the points with integer
first coordinate on the zero set of $(\nu,x)\mapsto J_\nu(x)$, respectively of $(\alpha,z)\mapsto L_j^{(\alpha)}(z)$. It was shown
in \cite{Baur} that these zero sets are disjoint unions of graphs of strictly increasing functions of the parameter, the
$m$-th of which emanates from the point $(-m,0)$. Up to the height $x$, respectively $\phi$, the $m$-th graph therefore carries exactly $\lfloor\nu_m(x)\rfloor+m$, respectively $\lfloor\alpha_m^{(j)}(\phi)\rfloor+m$, points having an integer
first coordinate. This gives the first equality in \eqref{eq:weylD} and \eqref{eq:landauD}, respectively. The sum rules $\sum_{m}(\nu_m(x)+m)=x^2/4$ and $\sum_{m}(\alpha_m^{(j)}(\phi)+m)=j\phi$ then turn the counts into the expected Weyl term and a remainder with a sign.

In this paper we prove analogous formulas for the disk with Neumann boundary conditions. Since the corresponding zero curves are no longer monotone, the counting argument has to be adapted. We first state the Neumann formulas below and then explain in Section~\ref{sec:intro_changes} which parts of the Dirichlet argument fail and what replaces them.

\subsection{The Neumann Laplacian on the disk}\label{sec:intro_weyl}

For a self-adjoint operator $H$ with discrete spectrum which is bounded from below
we put
\[
N_<(\mu,H):=\#\{n\in\N:\mu_n<\mu\},\qquad\mu\in\R,
\]
where $\mu_1\le\mu_2\le...$ are the eigenvalues of $H$, repeated according to multiplicity. Let $\tilde H_0^{D_R}$ denote the Neumann Laplacian on $D_R$. The role which the zeros of
$\nu\mapsto J_\nu(x)$ play in \eqref{eq:weylD} is now taken by the zeros of $\nu\mapsto J_\nu'(x)$, where $J_\nu'$ denotes the derivative of $J_\nu$ with respect to its argument. We will show that for fixed $x>0$ the function $\nu\mapsto J_\nu'(x)$, $\nu\in\C$, has infinitely many zeros. All of them are real and simple, and if
they are denoted by $\nu_1'(x)>\nu_2'(x)>...$, then $\nu_1'(x)>0$ and $\nu_m'(x)>-m$ for all $m\in\N$. Here the prime in $\nu_m'$ is part of the notation and does not indicate a derivative of the function $\nu_m$. We denote $\lceil t\rceil=\min\{k\in\Z:k\ge t\}$, so that
\begin{equation}\label{eq:ceil}
\lceil t\rceil-t=\{-t\}\in[0,1),\qquad t\in\R .
\end{equation}
Then the following holds.

\begin{theorem}[Neumann Weyl formula for the disk]\label{thm:weylN}
Let $R>0$ and $\mu>0$. Then
\begin{equation}\label{eq:weylN}
N_{<}(\mu,\tilde{H}_0^{D_R})=\sum_{m=1}^{\infty}\Bigl(\bigl\lceil\nu_m'(R\sqrt\mu)\bigr\rceil+m-1\Bigr)
=\frac{|D_R|}{4\pi}\mu+\sum_{m=1}^{\infty}  \bigl\{-\nu_m'(R\sqrt\mu) \bigr\},
\end{equation}
where all terms of both series are non-negative, only finitely many terms of the first series are different from zero and the
second series converges.
\end{theorem}

The second identity in \eqref{eq:weylN} follows from the sum rule
\begin{equation}\label{eq:sumruleN_intro}
\sum_{m=1}^{\infty} (\nu_m'(x)+m-1 )=\frac{x^2}{4},\qquad x>0,
\end{equation}
which we prove in Lemma~\ref{lem:sumrule}. Thus the Weyl term is again exact up to a remainder which is explicit and has a sign,
this time the opposite one, because the summands of the last series in \eqref{eq:weylN} are positive as soon as $m\ge R\sqrt{\mu}+1$. The Neumann side of P\'olya's conjecture for the disk follows directly.

\begin{corollary}[Neumann P\'olya inequality for the disk]\label{cor:polyaN}
For every $R>0$,
\[
N_<(\mu,\tilde{H}_0^{D_R})>\frac{|D_R|}{4\pi}\mu,\qquad\mu>0,
\]
or equivalently,
\[
\mu_{n+1}(D_R)<\frac{4\pi n}{|D_R|}, \qquad n\in\N.
\]
\end{corollary}

We emphasize that the inequalities of Corollary~\ref{cor:polyaN} are known from \cite{FLPS}. What is new is the identity
\eqref{eq:weylN} and the proof of the inequalities which results from it. This proof treats all $\mu>0$ at once and uses neither
asymptotic expansions of Bessel functions nor numerical verifications.

\subsection{Constant magnetic fields}\label{sec:intro_landau}

For a bounded domain $\Omega\subset\R^2$ with Lipschitz boundary and $B\ge0$ let $\tilde H_B^{\Omega}$ denote the Neumann realization
of the magnetic Laplacian $(-i\nabla+A)^2$ on $\Omega$ with constant magnetic field of strength $B$, that is, the self-adjoint
operator in $L^2(\Omega)$ associated with the closed quadratic form
\begin{equation}\label{eq:form}
\int_{\Omega}|(-i\nabla+A)u|^2\,\dd x,\qquad u\in H^1(\Omega),\qquad A(x)=\frac B2\begin{pmatrix}-x_2\\ x_1\end{pmatrix}.
\end{equation}
It has compact resolvent, and we denote its eigenvalues, repeated according to multiplicity, by
$\mu_1(\Omega,B)\le\mu_2(\Omega,B)\le...$\,. For $B=0$ we recover the Neumann Laplacian with $\mu_n(\Omega,0)=\mu_n(\Omega)$.

The magnetic Neumann Laplacian plays a central role in the Ginzburg--Landau theory of surface superconductivity, see the monograph
\cite{FournaisHelffer}. On the
disk it has been studied since the work of Saint-James \cite{SaintJames}, see \cite{HelfferLena} for a recent account. Its
spectrum differs from that of the Dirichlet realization in an essential way. Recall that the spectrum of the magnetic Laplacian
on the whole plane consists of the Landau levels $(2k-1)B$, $k\in\N$. All eigenvalues of $H_B^{D_R}$ lie above the lowest
Landau level $B$, and the eigenvalues with a fixed angular momentum lie above explicit Landau levels \cite{BaurWeidl}. In contrast, the
Neumann boundary condition creates eigenvalues below the lowest Landau level. For instance, $\mu_1(\Omega,B)<B$ for every bounded
planar domain $\Omega$, see \cite{CLPS}, and $\mu_1(\Omega,B)/B$ tends to the de~Gennes constant $\Theta_0\approx0.59$ as $B\to\infty$
if $\Omega$ is smooth \cite{FournaisHelffer}. Semiclassically, each Landau level carries $\phi$ states on a set of measure $|D_R|$,
where $\phi=BR^2/2$ is the normalized flux through $D_R$ as above. One therefore expects that about $(j+1)\phi$ eigenvalues of
$\tilde H_B^{D_R}$ lie below the Landau level $(2j+1)B$. The next theorem makes this precise.

The role of the Laguerre polynomials in \eqref{eq:landauD} is taken by the following polynomials. For $j\in\N_0$ let $L_j^{(\beta)}$ again denote the Laguerre polynomial of degree $j$ with parameter $\beta$
\cite[Chapter~V]{Szego}, and let
\begin{equation}\label{eq:Qj_intro}
Q_j(\beta,z):=j!\Bigl(2z\,\partial_zL_j^{(\beta)}(z)+(\beta-z)\,L_j^{(\beta)}(z)\Bigr),\qquad(\beta,z)\in\R^2 .
\end{equation}
For fixed $z>0$, $\beta \mapsto Q_j(\beta,z)$ is a monic polynomial of degree $j+1$ in $\beta$ that has $j+1$ distinct real zeros $\beta_1^{(j)}(z)>...>\beta_{j+1}^{(j)}(z)$, and they satisfy $\beta_1^{(j)}(z)\ge z$ and $\beta_{m}^{(j)}(z)> -m$ for $m=1, ..., j+1$. With this polynomial in place the following formula holds.

\begin{theorem}[Exact Neumann count at the Landau levels]\label{thm:landauN}
Let $R>0$, $B>0$, $j\in\mathbb{N}_0$ and $\phi=BR^2/2$. Then
\begin{equation}\label{eq:landauN}
N_{<}((2j+1)B,\tilde{H}_B^{D_R})=\sum_{m=1}^{j+1}\Bigl(\bigl\lceil\beta^{(j)}_m(\phi)\bigr\rceil+m-1\Bigr)
=(j+1)\phi+\sum_{m=1}^{j+1} \bigl\{-\beta^{(j)}_m(\phi)\bigr\}.
\end{equation}
In particular,
\begin{equation}\label{eq:twosidedN}
(j+1)\phi \leq N_<((2j+1)B,\tilde{H}_B^{D_R}) < (j+1)(\phi+1) ,
\end{equation}
with equality on the left if and only if all $\beta^{(j)}_m(\phi)$ are integers.
\end{theorem}

Theorem~\ref{thm:landauN} says that the semiclassically expected $(j+1)\phi$ states of the first $j+1$ Landau levels are all found strictly below the Landau level $(2j+1)B$, up to an explicit excess between $0$ and $j+1$. In contrast to
\eqref{eq:landauD}, the case $j=0$ is not trivial. Since $\beta_1^{(0)}(z)=z$, the number of eigenvalues below the lowest Landau
level is
\[
N_<(B,\tilde H_B^{D_R})=\lceil\phi\rceil .
\]

\begin{corollary}\label{cor:fluxN}
Let $R>0$, $B>0$ and $\phi=BR^2/2$.
\begin{enumerate}[label=\textup{(\roman*)}]
\item If $k,n\in\N$ and $(2k-1)B\le\mu_{n+1}(D_R,B)<(2k+1)B$, then
\[
\mu_{n+1}(D_R,B)<\Bigl(1+\frac{1}{2k}\Bigr)\frac{4\pi n}{|D_R|}.
\]
\item For all $n\in\N$,
\[
\mu_{n+1}(D_R,B)<\Bigl(2\Bigl\lfloor\frac n\phi\Bigr\rfloor+1\Bigr)B\le\frac{4\pi n}{|D_R|}+B .
\]
\item For all $\mu>0$,
\begin{equation*}
N_<(\mu,\tilde H_B^{D_R}) \ge \#\{k\in\N:(2k-1)B\le\mu\}\cdot\phi .
\end{equation*}
\end{enumerate}
\end{corollary}

Part~(i) is the counterpart of
\cite[Corollary~1.4\,(i)]{Baur}. It covers all eigenvalues $\mu_{n+1}(D_R,B)\ge B$, and the excess factor $(1+\frac1{2k})$ is the closer
to one, the more Landau levels lie below $\mu_{n+1}(D_R,B)$. Part~(ii) shows that the Neumann P\'olya inequality \eqref{eq:polyaN} for the disk is stable under
a constant magnetic field up to the additive error $B$. Letting $B\to0$ in (ii), we recover \eqref{eq:polyaN} for the disk in its
non-strict form, since the eigenvalues depend continuously on $B$. The bound in part~(iii) is the Neumann counterpart of the flux-resolved P\'olya-type bound of Frank, Loss and Weidl
\cite[Theorem~2.2]{FLW} for the magnetic Dirichlet Laplacian on tiling domains, which was shown to be valid also for the disk in
\cite[Corollary~1.4]{Baur}. 

As in the Dirichlet case, if one lets $j\to\infty$ in Theorem~\ref{thm:landauN} along $\phi=x^2/(4j)$ with fixed $x=R\sqrt\mu$, then $(2j+1)B\to\mu$,
$(j+1)\phi\to x^2/4$ and one can show that
\begin{equation*}
\nu_m'(x)=\lim_{j\to\infty}\beta^{(j)}_m\Bigl(\frac{x^2}{4j}\Bigr).
\end{equation*}
The sum rule \eqref{eq:sumruleN_intro} then becomes the termwise limit of
Vieta's formula \eqref{eq:vietaQ} along $\phi=\frac{x^2}{4j}$, $j\to\infty$, and \eqref{eq:landauN} formally turns into \eqref{eq:weylN}. Our proof of Theorem~\ref{thm:weylN} does not use this limit.

\subsection{What is different from the Dirichlet case}\label{sec:intro_changes}

We now explain why the proofs of \cite{Baur} do not carry over, and describe the ideas which replace them. For definiteness we discuss mostly the non-magnetic case. The magnetic case is analogous.

\begin{figure}[t]
\centering
\begin{tikzpicture}[x=0.8cm,y=0.6cm]
\fill[gray!18] (0,0) -- (-7.6,7.6) -- (-7.6,0) -- cycle;
\fill[gray!18] (0,0) -- (7.4,7.4) -- (7.4,0) -- cycle;
\foreach \a in {-7,...,7} \draw[gray!50] (\a,0) -- (\a,10);
\draw[->] (-7.6,0) -- (8.0,0) node[right] {$\nu$};
\draw[->] (-7.6,0) -- (-7.6,11.2) node[above] {$x$};
\foreach \a in {-7,...,7} \draw (\a,0) -- (\a,-0.15) node[below,font=\small] {$\a$};
\foreach \y in {2,4,6,8,10} \draw (-7.6,\y) -- (-7.72,\y) node[left,font=\small] {$\y$};
\node[font=\scriptsize,rotate=-36.87] at (-5.75,5.05) {$x=-\nu$};
\node[font=\scriptsize,rotate=36.87] at (5.75,5.05) {$x=\nu$};
\draw[dashed] (-7.6,7.3) -- (7.4,7.3) node[right,font=\small] {$x=R\sqrt\mu$};
\begin{scope}
\clip (-7.6,0) rectangle (7.4,10);
\draw[thick] plot coordinates {(-0.0000,0.0000) (0.0078,0.1250) (0.0306,0.2500) (0.0670,0.3750) (0.1152,0.5000) (0.1732,0.6250) (0.2393,0.7500) (0.3120,0.8750) (0.3900,1.0000) (0.5008,1.1667) (0.6176,1.3333) (0.7393,1.5000) (0.8650,1.6667) (0.9939,1.8333) (1.1254,2.0000) (1.2593,2.1667) (1.3952,2.3333) (1.5327,2.5000) (1.6718,2.6667) (1.8121,2.8333) (1.9537,3.0000) (2.0963,3.1667) (2.2399,3.3333) (2.3843,3.5000) (2.5296,3.6667) (2.6755,3.8333) (2.8222,4.0000) (2.9694,4.1667) (3.1173,4.3333) (3.2656,4.5000) (3.4145,4.6667) (3.5638,4.8333) (3.7135,5.0000) (3.8637,5.1667) (4.0143,5.3333) (4.1652,5.5000) (4.3165,5.6667) (4.4680,5.8333) (4.6199,6.0000) (4.7721,6.1667) (4.9246,6.3333) (5.0774,6.5000) (5.2304,6.6667) (5.3836,6.8333) (5.5371,7.0000) (5.6908,7.1667) (5.8447,7.3333) (5.9988,7.5000) (6.1531,7.6667) (6.3077,7.8333) (6.4624,8.0000) (6.6172,8.1667) (6.7723,8.3333) (6.9275,8.5000) (7.0828,8.6667) (7.2383,8.8333) (7.3940,9.0000) (7.5498,9.1667) (7.7058,9.3333) (7.8618,9.5000) (8.0180,9.6667) (8.1744,9.8333) (8.3308,10.0000)};
\draw[thick] plot coordinates {(-1.0000,0.0000) (-1.0039,0.1250) (-1.0148,0.2500) (-1.0312,0.3750) (-1.0508,0.5000) (-1.0711,0.6250) (-1.0897,0.7500) (-1.1045,0.8750) (-1.1141,1.0000) (-1.1166,1.1667) (-1.1062,1.3333) (-1.0831,1.5000) (-1.0481,1.6667) (-1.0024,1.8333) (-0.9475,2.0000) (-0.8848,2.1667) (-0.8153,2.3333) (-0.7400,2.5000) (-0.6597,2.6667) (-0.5751,2.8333) (-0.4865,3.0000) (-0.3946,3.1667) (-0.2996,3.3333) (-0.2018,3.5000) (-0.1015,3.6667) (0.0010,3.8333) (0.1056,4.0000) (0.2122,4.1667) (0.3205,4.3333) (0.4305,4.5000) (0.5419,4.6667) (0.6549,4.8333) (0.7691,5.0000) (0.8846,5.1667) (1.0013,5.3333) (1.1191,5.5000) (1.2380,5.6667) (1.3579,5.8333) (1.4787,6.0000) (1.6004,6.1667) (1.7229,6.3333) (1.8463,6.5000) (1.9705,6.6667) (2.0954,6.8333) (2.2210,7.0000) (2.3473,7.1667) (2.4743,7.3333) (2.6019,7.5000) (2.7300,7.6667) (2.8588,7.8333) (2.9881,8.0000) (3.1180,8.1667) (3.2484,8.3333) (3.3793,8.5000) (3.5107,8.6667) (3.6425,8.8333) (3.7748,9.0000) (3.9076,9.1667) (4.0407,9.3333) (4.1743,9.5000) (4.3083,9.6667) (4.4427,9.8333) (4.5774,10.0000)};
\draw[thick] plot coordinates {(-2.0000,0.0000) (-2.0000,0.1250) (-2.0001,0.2500) (-2.0006,0.3750) (-2.0019,0.5000) (-2.0044,0.6250) (-2.0088,0.7500) (-2.0155,0.8750) (-2.0248,1.0000) (-2.0411,1.1667) (-2.0611,1.3333) (-2.0826,1.5000) (-2.1030,1.6667) (-2.1197,1.8333) (-2.1302,2.0000) (-2.1328,2.1667) (-2.1264,2.3333) (-2.1110,2.5000) (-2.0867,2.6667) (-2.0543,2.8333) (-2.0144,3.0000) (-1.9680,3.1667) (-1.9157,3.3333) (-1.8582,3.5000) (-1.7961,3.6667) (-1.7298,3.8333) (-1.6598,4.0000) (-1.5864,4.1667) (-1.5099,4.3333) (-1.4306,4.5000) (-1.3487,4.6667) (-1.2645,4.8333) (-1.1780,5.0000) (-1.0894,5.1667) (-0.9990,5.3333) (-0.9067,5.5000) (-0.8127,5.6667) (-0.7171,5.8333) (-0.6200,6.0000) (-0.5215,6.1667) (-0.4216,6.3333) (-0.3205,6.5000) (-0.2181,6.6667) (-0.1145,6.8333) (-0.0098,7.0000) (0.0959,7.1667) (0.2027,7.3333) (0.3104,7.5000) (0.4191,7.6667) (0.5287,7.8333) (0.6391,8.0000) (0.7504,8.1667) (0.8625,8.3333) (0.9753,8.5000) (1.0889,8.6667) (1.2032,8.8333) (1.3183,9.0000) (1.4339,9.1667) (1.5503,9.3333) (1.6673,9.5000) (1.7849,9.6667) (1.9030,9.8333) (2.0218,10.0000)};
\draw[thick] plot coordinates {(-3.0000,0.0000) (-3.0000,0.1250) (-3.0000,0.2500) (-3.0000,0.3750) (-3.0000,0.5000) (-3.0001,0.6250) (-3.0002,0.7500) (-3.0005,0.8750) (-3.0011,1.0000) (-3.0027,1.1667) (-3.0056,1.3333) (-3.0106,1.5000) (-3.0182,1.6667) (-3.0290,1.8333) (-3.0431,2.0000) (-3.0600,2.1667) (-3.0788,2.3333) (-3.0978,2.5000) (-3.1152,2.6667) (-3.1290,2.8333) (-3.1377,3.0000) (-3.1401,3.1667) (-3.1353,3.3333) (-3.1233,3.5000) (-3.1042,3.6667) (-3.0783,3.8333) (-3.0462,4.0000) (-3.0085,4.1667) (-2.9656,4.3333) (-2.9180,4.5000) (-2.8663,4.6667) (-2.8107,4.8333) (-2.7517,5.0000) (-2.6895,5.1667) (-2.6243,5.3333) (-2.5565,5.5000) (-2.4861,5.6667) (-2.4135,5.8333) (-2.3386,6.0000) (-2.2617,6.1667) (-2.1828,6.3333) (-2.1021,6.5000) (-2.0198,6.6667) (-1.9357,6.8333) (-1.8502,7.0000) (-1.7631,7.1667) (-1.6747,7.3333) (-1.5849,7.5000) (-1.4939,7.6667) (-1.4016,7.8333) (-1.3082,8.0000) (-1.2136,8.1667) (-1.1179,8.3333) (-1.0212,8.5000) (-0.9235,8.6667) (-0.8248,8.8333) (-0.7252,9.0000) (-0.6247,9.1667) (-0.5233,9.3333) (-0.4211,9.5000) (-0.3181,9.6667) (-0.2142,9.8333) (-0.1096,10.0000)};
\draw[thick] plot coordinates {(-4.0000,0.0000) (-4.0000,0.1250) (-4.0000,0.2500) (-4.0000,0.3750) (-4.0000,0.5000) (-4.0000,0.6250) (-4.0000,0.7500) (-4.0000,0.8750) (-4.0000,1.0000) (-4.0001,1.1667) (-4.0002,1.3333) (-4.0005,1.5000) (-4.0012,1.6667) (-4.0023,1.8333) (-4.0044,2.0000) (-4.0076,2.1667) (-4.0125,2.3333) (-4.0195,2.5000) (-4.0291,2.6667) (-4.0412,2.8333) (-4.0559,3.0000) (-4.0725,3.1667) (-4.0901,3.3333) (-4.1073,3.5000) (-4.1226,3.6667) (-4.1347,3.8333) (-4.1422,4.0000) (-4.1444,4.1667) (-4.1405,4.3333) (-4.1305,4.5000) (-4.1145,4.6667) (-4.0927,4.8333) (-4.0654,5.0000) (-4.0332,5.1667) (-3.9963,5.3333) (-3.9553,5.5000) (-3.9104,5.6667) (-3.8621,5.8333) (-3.8105,6.0000) (-3.7559,6.1667) (-3.6985,6.3333) (-3.6386,6.5000) (-3.5763,6.6667) (-3.5118,6.8333) (-3.4452,7.0000) (-3.3765,7.1667) (-3.3060,7.3333) (-3.2338,7.5000) (-3.1598,7.6667) (-3.0842,7.8333) (-3.0071,8.0000) (-2.9286,8.1667) (-2.8486,8.3333) (-2.7673,8.5000) (-2.6847,8.6667) (-2.6009,8.8333) (-2.5159,9.0000) (-2.4297,9.1667) (-2.3425,9.3333) (-2.2542,9.5000) (-2.1648,9.6667) (-2.0745,9.8333) (-1.9832,10.0000)};
\draw[thick] plot coordinates {(-5.0000,0.0000) (-5.0000,0.1250) (-5.0000,0.2500) (-5.0000,0.3750) (-5.0000,0.5000) (-5.0000,0.6250) (-5.0000,0.7500) (-5.0000,0.8750) (-5.0000,1.0000) (-5.0000,1.1667) (-5.0000,1.3333) (-5.0000,1.5000) (-5.0000,1.6667) (-5.0001,1.8333) (-5.0002,2.0000) (-5.0005,2.1667) (-5.0010,2.3333) (-5.0018,2.5000) (-5.0031,2.6667) (-5.0052,2.8333) (-5.0083,3.0000) (-5.0129,3.1667) (-5.0191,3.3333) (-5.0275,3.5000) (-5.0380,3.6667) (-5.0508,3.8333) (-5.0656,4.0000) (-5.0816,4.1667) (-5.0981,4.3333) (-5.1139,4.5000) (-5.1278,4.6667) (-5.1386,4.8333) (-5.1453,5.0000) (-5.1472,5.1667) (-5.1440,5.3333) (-5.1354,5.5000) (-5.1214,5.6667) (-5.1023,5.8333) (-5.0784,6.0000) (-5.0501,6.1667) (-5.0175,6.3333) (-4.9811,6.5000) (-4.9412,6.6667) (-4.8980,6.8333) (-4.8519,7.0000) (-4.8029,7.1667) (-4.7513,7.3333) (-4.6973,7.5000) (-4.6411,7.6667) (-4.5827,7.8333) (-4.5222,8.0000) (-4.4599,8.1667) (-4.3958,8.3333) (-4.3299,8.5000) (-4.2624,8.6667) (-4.1933,8.8333) (-4.1228,9.0000) (-4.0508,9.1667) (-3.9774,9.3333) (-3.9028,9.5000) (-3.8268,9.6667) (-3.7496,9.8333) (-3.6713,10.0000)};
\draw[thick] plot coordinates {(-6.0000,0.0000) (-6.0000,0.1250) (-6.0000,0.2500) (-6.0000,0.3750) (-6.0000,0.5000) (-6.0000,0.6250) (-6.0000,0.7500) (-6.0000,0.8750) (-6.0000,1.0000) (-6.0000,1.1667) (-6.0000,1.3333) (-6.0000,1.5000) (-6.0000,1.6667) (-6.0000,1.8333) (-6.0000,2.0000) (-6.0000,2.1667) (-6.0000,2.3333) (-6.0001,2.5000) (-6.0002,2.6667) (-6.0004,2.8333) (-6.0007,3.0000) (-6.0013,3.1667) (-6.0021,3.3333) (-6.0035,3.5000) (-6.0055,3.6667) (-6.0084,3.8333) (-6.0125,4.0000) (-6.0180,4.1667) (-6.0252,4.3333) (-6.0344,4.5000) (-6.0456,4.6667) (-6.0586,4.8333) (-6.0732,5.0000) (-6.0887,5.1667) (-6.1042,5.3333) (-6.1189,5.5000) (-6.1316,5.6667) (-6.1414,5.8333) (-6.1475,6.0000) (-6.1493,6.1667) (-6.1465,6.3333) (-6.1388,6.5000) (-6.1264,6.6667) (-6.1094,6.8333) (-6.0880,7.0000) (-6.0625,7.1667) (-6.0331,7.3333) (-6.0003,7.5000) (-5.9641,7.6667) (-5.9249,7.8333) (-5.8829,8.0000) (-5.8383,8.1667) (-5.7912,8.3333) (-5.7418,8.5000) (-5.6903,8.6667) (-5.6367,8.8333) (-5.5811,9.0000) (-5.5238,9.1667) (-5.4647,9.3333) (-5.4039,9.5000) (-5.3416,9.6667) (-5.2777,9.8333) (-5.2124,10.0000)};
\draw[thick] plot coordinates {(-7.0000,0.0000) (-7.0000,0.1250) (-7.0000,0.2500) (-7.0000,0.3750) (-7.0000,0.5000) (-7.0000,0.6250) (-7.0000,0.7500) (-7.0000,0.8750) (-7.0000,1.0000) (-7.0000,1.1667) (-7.0000,1.3333) (-7.0000,1.5000) (-7.0000,1.6667) (-7.0000,1.8333) (-7.0000,2.0000) (-7.0000,2.1667) (-7.0000,2.3333) (-7.0000,2.5000) (-7.0000,2.6667) (-7.0000,2.8333) (-7.0000,3.0000) (-7.0001,3.1667) (-7.0002,3.3333) (-7.0003,3.5000) (-7.0005,3.6667) (-7.0009,3.8333) (-7.0014,4.0000) (-7.0023,4.1667) (-7.0036,4.3333) (-7.0054,4.5000) (-7.0081,4.6667) (-7.0117,4.8333) (-7.0165,5.0000) (-7.0228,5.1667) (-7.0307,5.3333) (-7.0405,5.5000) (-7.0520,5.6667) (-7.0651,5.8333) (-7.0794,6.0000) (-7.0943,6.1667) (-7.1091,6.3333) (-7.1228,6.5000) (-7.1346,6.6667) (-7.1436,6.8333) (-7.1493,7.0000) (-7.1510,7.1667) (-7.1484,7.3333) (-7.1415,7.5000) (-7.1302,7.6667) (-7.1148,7.8333) (-7.0953,8.0000) (-7.0720,8.1667) (-7.0452,8.3333) (-7.0151,8.5000) (-6.9820,8.6667) (-6.9459,8.8333) (-6.9073,9.0000) (-6.8661,9.1667) (-6.8226,9.3333) (-6.7769,9.5000) (-6.7292,9.6667) (-6.6795,9.8333) (-6.6279,10.0000)};
\draw[thick] plot coordinates {(-8.0000,0.0000) (-8.0000,0.1250) (-8.0000,0.2500) (-8.0000,0.3750) (-8.0000,0.5000) (-8.0000,0.6250) (-8.0000,0.7500) (-8.0000,0.8750) (-8.0000,1.0000) (-8.0000,1.1667) (-8.0000,1.3333) (-8.0000,1.5000) (-8.0000,1.6667) (-8.0000,1.8333) (-8.0000,2.0000) (-8.0000,2.1667) (-8.0000,2.3333) (-8.0000,2.5000) (-8.0000,2.6667) (-8.0000,2.8333) (-8.0000,3.0000) (-8.0000,3.1667) (-8.0000,3.3333) (-8.0000,3.5000) (-8.0000,3.6667) (-8.0001,3.8333) (-8.0001,4.0000) (-8.0002,4.1667) (-8.0004,4.3333) (-8.0006,4.5000) (-8.0010,4.6667) (-8.0015,4.8333) (-8.0023,5.0000) (-8.0035,5.1667) (-8.0052,5.3333) (-8.0076,5.5000) (-8.0107,5.6667) (-8.0149,5.8333) (-8.0204,6.0000) (-8.0273,6.1667) (-8.0357,6.3333) (-8.0458,6.5000) (-8.0575,6.6667) (-8.0706,6.8333) (-8.0846,7.0000) (-8.0989,7.1667) (-8.1130,7.3333) (-8.1260,7.5000) (-8.1370,7.6667) (-8.1454,7.8333) (-8.1507,8.0000) (-8.1522,8.1667) (-8.1499,8.3333) (-8.1436,8.5000) (-8.1333,8.6667) (-8.1190,8.8333) (-8.1011,9.0000) (-8.0797,9.1667) (-8.0549,9.3333) (-8.0270,9.5000) (-7.9963,9.6667) (-7.9629,9.8333) (-7.9269,10.0000)};
\end{scope}
\fill (0,0) circle (2.2pt);
\draw[fill=white] (-7,8.5778) circle (2.2pt);
\draw[fill=white] (-6,7.5013) circle (2.2pt);
\fill (-5,6.4156) circle (2.2pt);
\fill (-4,5.3176) circle (2.2pt);
\draw[fill=white] (-4,9.2824) circle (2.2pt);
\fill (-3,4.2012) circle (2.2pt);
\draw[fill=white] (-3,8.0152) circle (2.2pt);
\fill (-2,3.0542) circle (2.2pt);
\fill (-2,6.7061) circle (2.2pt);
\draw[fill=white] (-2,9.9695) circle (2.2pt);
\fill (-1,1.8412) circle (2.2pt);
\fill (-1,5.3314) circle (2.2pt);
\draw[fill=white] (-1,8.5363) circle (2.2pt);
\fill (0,3.8317) circle (2.2pt);
\fill (0,7.0156) circle (2.2pt);
\fill (1,1.8412) circle (2.2pt);
\fill (1,5.3314) circle (2.2pt);
\draw[fill=white] (1,8.5363) circle (2.2pt);
\fill (2,3.0542) circle (2.2pt);
\fill (2,6.7061) circle (2.2pt);
\draw[fill=white] (2,9.9695) circle (2.2pt);
\fill (3,4.2012) circle (2.2pt);
\draw[fill=white] (3,8.0152) circle (2.2pt);
\fill (4,5.3176) circle (2.2pt);
\draw[fill=white] (4,9.2824) circle (2.2pt);
\fill (5,6.4156) circle (2.2pt);
\draw[fill=white] (6,7.5013) circle (2.2pt);
\draw[fill=white] (7,8.5778) circle (2.2pt);
\draw (5.8139,7.48) -- (5.8139,7.12);
\draw (2.4488,7.48) -- (2.4488,7.12);
\draw (0.1812,7.48) -- (0.1812,7.12);
\draw (-1.6925,7.48) -- (-1.6925,7.12);
\draw (-3.3203,7.48) -- (-3.3203,7.12);
\draw (-4.7618,7.48) -- (-4.7618,7.12);
\draw (-6.0393,7.48) -- (-6.0393,7.12);
\draw (-7.1493,7.48) -- (-7.1493,7.12);
\node[right,font=\small] at (7.4,9.156) {$\nu_1'$};
\node[above,font=\small] at (4.577,10) {$\nu_{2}'$};
\node[above,font=\small] at (2.022,10) {$\nu_{3}'$};
\node[above,font=\small] at (-0.110,10) {$\nu_{4}'$};
\node[above,font=\small] at (-1.983,10) {$\nu_{5}'$};
\node[above,font=\small] at (-3.671,10) {$\nu_{6}'$};
\node[above,font=\small] at (-5.212,10) {$\nu_{7}'$};
\node[above,font=\small] at (-6.628,10) {$\nu_{8}'$};
\end{tikzpicture}
\caption{The zero set of $(\nu,x)\mapsto J_\nu'(x)$ in $\R\times(0,\infty)$ consists of the graphs of the functions
$x\mapsto\nu_m'(x)$, $m\in\N$, where the $m$-th graph emanates from the point $(-(m-1),0)$. In the shaded region $|\nu|>x$ the curves move to the left, in the region $|\nu|<x$ they move to the right. }
\label{fig:bessel}
\end{figure}
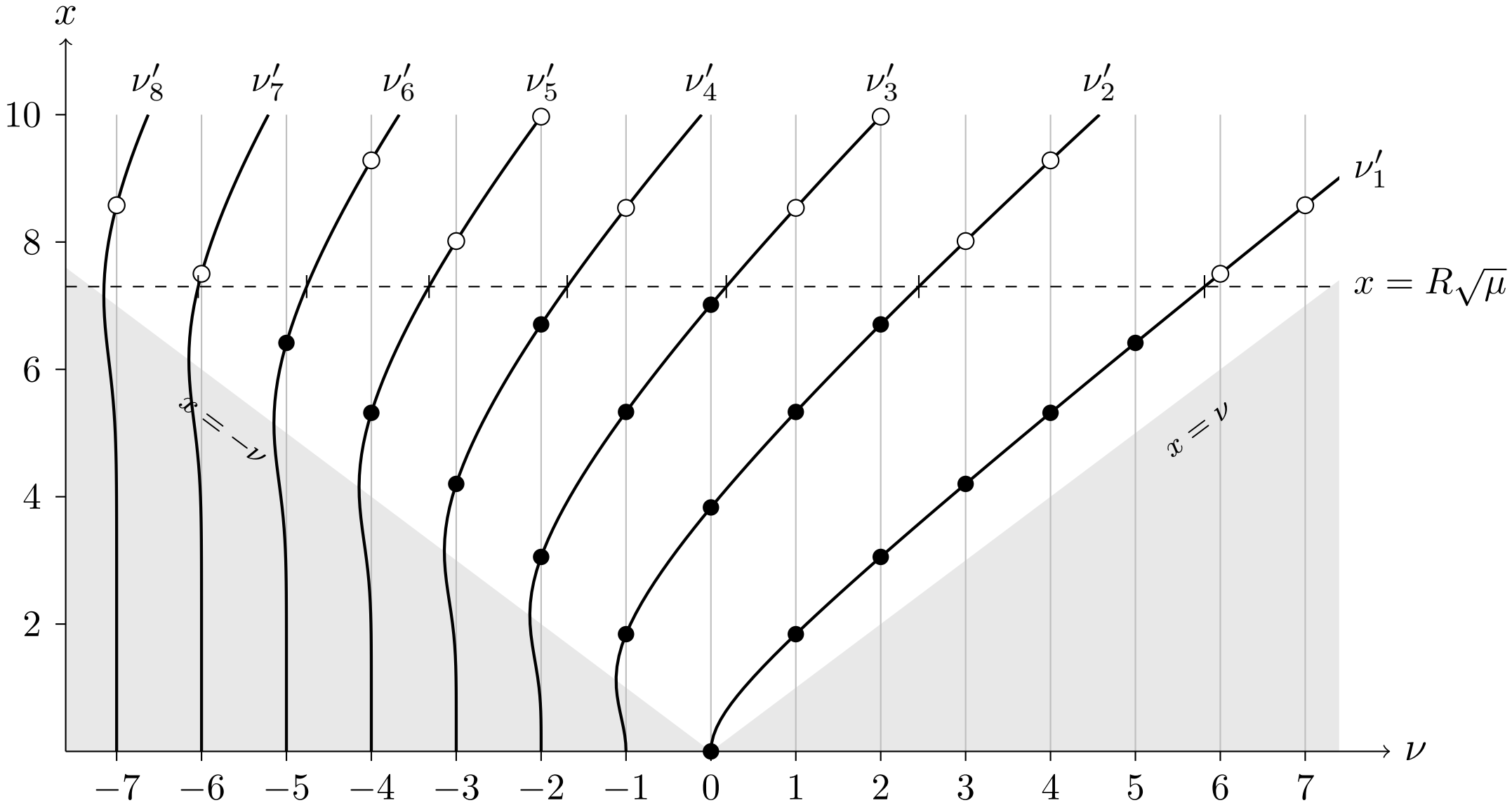

As $x\to0$, the zeros of $\nu\mapsto J_\nu'(x)$ tend to the zeros $0,-1,-2,...$ of the
function $1/\Gamma(\nu)$. The zero curve through the point $(0,0)$ moves to the right as $x$ increases. For $m\ge2$, however, the
curve emanating from $(-(m-1),0)$ first moves to the \emph{left}, turns at a point of the line $x=-\nu$, where the function
$x\mapsto J_\nu'(x)$ has a double zero, and only then moves to the right, see Figure~\ref{fig:bessel}. Consequently, the zero set
of $(\nu,x)\mapsto J_\nu'(x)$ is not a union of graphs of functions of $\nu$. The implicit function theorem cannot be applied with
respect to $x$ at the turning points, and neither the description of the zero set by increasing functions of the parameter nor the uniqueness principle, on which the
proofs of \cite[Propositions~2.2 and~4.3]{Baur} are built, is available.

We therefore describe the zero set directly as the union of the graphs
of the functions $x\mapsto\nu_m'(x)$. For this we need to know in advance that the zeros of $\nu\mapsto J_\nu'(x)$ are real and
simple. In the main line of argument of \cite{Baur}, the simplicity of the zeros with respect to the parameter was a consequence of the structure of the zero set. Here we follow the alternative approach of \cite[Section~6]{Baur}. We realize the numbers $\nu_m'(x)$ as the eigenvalues of a Jacobi operator $S_x$, see
Section~\ref{sec:jacobiB}, which is built from the Jacobi operator $T_x$ of \cite[Section~6.1]{Baur} by adding one row and one column. This realization yields that the zero curves move to the right exactly in the region $|\nu|<x$, which is the classically allowed region of Bessel's
equation of order $\nu$ at the point $x$, and they move to the left in the forbidden region $|\nu|>x$.

Monotonicity of the zero curves fails, but it is needed only where a
curve crosses a vertical line $\nu=l$ with $l\in\Z$, since only these points correspond to eigenvalues. If $l\in\Z$ and
$J_l'(t)=0$ for some $t>0$, then $t>|l|$. This is the classical fact that the positive zeros of $J_l'$ exceed $|l|$, see
\cite[\S10.21(i)]{DLMF}. Every crossing of a line $\nu=l$, $l\in\Z$, takes place from left
to right, so each curve crosses each of these lines at most once and cannot return. The number of crossings of the $m$-th curve
below the height $x$ is then determined by the single number $\nu_m'(x)$, see Corollary~\ref{cor:crossing}. It is at this point that
the integrality of the order enters. For non-integer $\nu<0$ the function $J_\nu$ is unbounded at the origin, and $J_\nu'$ does
have zeros in the forbidden region, namely along the folded parts of the zero curves. 

For $m\ge2$, the $x\mapsto \nu_m'(x)$ starts at $-(m-1)$, then dips below this value, but stays above $-m$. It
therefore crosses the lines $\nu=l$ with $-m<l<\nu_m'(x)$ below the height $x$, which gives
$\lceil\nu_m'(x)\rceil+m-1$ points. The first curve satisfies $\nu_1'(x)>0$ and does not return to the line $\nu=0$, so it
contributes one point less. This is compensated by the eigenvalue $0$ of the Neumann Laplacian, whose eigenfunction is constant
and which may be thought of as the starting point $(0,0)$ of the first curve. 

Figure~\ref{fig:bessel} illustrates the structure of the zero set as described above. The dots are the
points of the curves with integer $\nu$, together with the point $(0,0)$. A dot $(l,t)$ with $t>0$ corresponds to the eigenvalue
$t^2/R^2$ of the Neumann Laplacian on $D_R$ with angular momentum $l$, and $(0,0)$ corresponds to the eigenvalue $0$. All dots with $t>0$
lie in the unshaded region $\{ (\nu,x) \,:\, |\nu| < x\}$.

In the magnetic case, there is another difficulty: contrary to the Dirichlet case, strict monotonicity of $\mu_{m,l}/B$ for eigenvalue branches $\mu_{m,l}$ of the magnetic Neumann Laplacian fails. We replace it by a formula for the derivative of an
eigenvalue branch with respect to the flux, see Lemma~\ref{lem:hadamard}. It shows that the quotient $\mu_{m,l}/B$ is decreasing whenever a branch meets a Landau level and this local information suffices.

\subsection{Organization of the paper}

Section~\ref{sec:crossing} contains an elementary lemma on functions which cross a given level only upwards. It replaces the monotonicity of the zero curves in the counting arguments. Sections~\ref{sec:bessel} and~\ref{sec:weyl} are concerned with the
non-magnetic problem. In Section~\ref{sec:bessel} we study the zeros of $\nu\mapsto J_\nu'(x)$ as functions of $x$ and prove the sum rule \eqref{eq:sumruleN_intro} and in Section~\ref{sec:weyl} we prove Theorem~\ref{thm:weylN} and
Corollary~\ref{cor:polyaN}. Sections~\ref{sec:Q}-\ref{sec:Neumann_landau_count} are concerned with the magnetic problem.
Section~\ref{sec:Q} is parallel to Section~\ref{sec:bessel} and contains the description of the zeros of
$\beta\mapsto Q_j(\beta,z)$ as functions of $z$. In Section~\ref{sec:magnetic} we reduce the eigenvalue count of the magnetic Neumann Laplacian on the disk to these zeros and in Section~\ref{sec:Neumann_landau_count} we prove Theorem~\ref{thm:landauN} and Corollary~\ref{cor:fluxN}. Finally, in
Section~\ref{sec:extensions} we prove counting formulas for the Neumann disk with an Aharonov-Bohm flux and for Neumann balls in higher dimensions. 

\section{Functions which cross a level only upwards}\label{sec:crossing}

In \cite{Baur}, the points with integer first coordinate on a zero curve were counted with the help of the monotonicity of the
curve. The following lemma shows that for this purpose it suffices to know the sign of the derivative at the points where the
curve attains the level in question.

\begin{lemma}\label{lem:crossing}
Let $b\colon[0,\infty)\to\R$ be continuous on $[0,\infty)$ and differentiable on $(0,\infty)$, and let $k\in\R$ be such that
$b'(t)>0$ for every $t>0$ with $b(t)=k$.
\begin{enumerate}[label=\textup{(\roman*)}]
\item If $t_0>0$ such that $b(t_0)=k$, then $b(t)<k$ for $t\in (0,t_0)$ and $b(t)>k$ for $t\in (t_0,\infty)$. In particular, $b$ attains the value $k$ at
most once in $(0,\infty)$.
\item If $b(t)>k$ for all sufficiently small $t>0$, then $b(t)>k$ for all $t>0$.
\item If $b(t)<k$ for all sufficiently small $t>0$, then for every $T>0$ the value $k$ is attained in $(0,T)$ if and only if
$b(T)>k$.
\end{enumerate}
\end{lemma}

\begin{proof}
(i) Since $b'(t_0)>0$, there is $\varepsilon\in(0,t_0)$ such that $b(t)<k$ for $ t\in (t_0-\varepsilon,t_0)$ and $b(t)>k$ for 
$t\in (t_0,t_0+\varepsilon)$. Suppose that $b(t)\le k$ for some $t\in (t_0,\infty)$, and let $t_1:=\inf\{t>t_0:b(t)\le k\}$. Then
$t_1\ge t_0+\varepsilon$, $b(t)>k$ for $ t \in (t_0,t_1)$ and $b(t_1)=k$ by continuity. Hence
$b'(t_1)=\lim_{t\nearrow t_1}\frac{b(t)-k}{t-t_1}\le0$, which is a contradiction. Therefore $b(t)> k$ for $t\in (t_0,\infty)$. The assertion that $b(t)<k$ for $t\in (0,t_0)$ is argued in the same way.

(ii) If $b(t)\le k$ for some $t>0$, then by the intermediate value theorem there is $t_0\in(0,t]$ with $b(t_0)=k$, and (i) gives
$b(t)<k$ for $t\in (0, t_0)$, which contradicts the assumption.

(iii) If $b(t_0)=k$ for some $t_0\in(0,T)$, then $b(T)>k$ by (i). Conversely, if $b(T)>k$, then, since $b(t)<k$ for $t$ close to $0$, the
intermediate value theorem provides a point $t_0\in(0,T)$ with $b(t_0)=k$.
\end{proof}

We apply Lemma~\ref{lem:crossing} to all integer levels simultaneously.

\begin{corollary}\label{cor:crossing}
Let $b\colon[0,\infty)\to\R$ be continuous on $[0,\infty)$ and differentiable on $(0,\infty)$ with $b_0:=b(0)\in\Z$, and assume
that $b'(t)>0$ for every $t>0$ with $b(t)\in\Z$. Let $T>0$.
\begin{enumerate}[label=\textup{(\roman*)}]
\item If $b(t)>b_0$ for all sufficiently small $t>0$, then $b(t)>b_0$ for $t>0$ and
\[
\#\{t\in(0,T):b(t)\in\Z\}=\lceil b(T)\rceil-b_0-1 .
\]
\item If $b(t)<b_0$ for all sufficiently small $t>0$, then $b(t)>b_0-1$ for $t>0$ and
\[
\#\{t\in(0,T):b(t)\in\Z\}=\lceil b(T)\rceil-b_0 .
\]
\end{enumerate}
\end{corollary}

\begin{proof}
By Lemma~\ref{lem:crossing}\,(i), every integer is attained by $b$ at most once in $(0,\infty)$, so in both cases we have to count
the integers $k$ which are attained in $(0,T)$.

(i) By Lemma~\ref{lem:crossing}\,(ii) with $k=b_0$ we have $b(t)>b_0$ for $t>0$, so no integer $k\le b_0$ is attained. If
$k\in\Z$ and $k>b_0$, then $b(t)<k$ near $0$ by continuity, and by Lemma~\ref{lem:crossing}\,(iii) the value $k$ is attained in
$(0,T)$ if and only if $k<b(T)$. The number of integers $k$ with $b_0<k<b(T)$ is precisely $\lceil b(T)\rceil-b_0-1$.

(ii) If $k\in\Z$ and $k\le b_0-1$, then $b(t)>k$ near $0$ by continuity, and Lemma~\ref{lem:crossing}\,(ii) shows that $b(t)>k$ for
$t>0$. In particular $b(t)>b_0-1$ for
$t>0$. If $k\in\Z$ and $k\ge b_0$, then $b(t)<b_0 \leq k$ near $0$ by assumption. By Lemma~\ref{lem:crossing}\,(iii) we have to count the integers $k$ with $b_0\le k<b(T)$. Since
$b(T)>b_0-1$, their number is $\lceil b(T)\rceil-b_0$.
\end{proof}

The crossing counts above are best understood with Figure \ref{fig:bessel}. The functions $x\mapsto \nu_m'(x)$ that live on the vertical axis are instances of the function $b$ in the corollary. Case~(i) of the corollary captures the behaviour of $x\mapsto \nu_1'(x)$ where no left-turn occurs, while case~(ii) captures the case $x\mapsto \nu_m'(x)$, $m\geq 2$, where the curve initially turns to the left, but does not cross integer levels below $-(m-1)$.

\section{Zeros of \texorpdfstring{$J_\nu'(x)$}{J'(x)} as functions of \texorpdfstring{$x$}{x}}\label{sec:bessel}

\subsection{The functions \texorpdfstring{$E$}{E} and \texorpdfstring{$F$}{F}}

As in \cite[Section 4]{Baur}, we put for $(\nu,x)\in\C^2$ 
\begin{equation}\label{eq:E}
E(\nu,x):=\sum_{k=0}^{\infty}\frac{(-\tfrac{x^2}{4})^k}{k!\,\Gamma(\nu+k+1)},
\end{equation}
where $1/\Gamma$ is understood as an entire function. By \cite[Lemma~4.1]{Baur}, $E$ is an entire function on $\C^2$ which is real
for real arguments, and $E(\nu,x)= (\frac x2)^{-\nu}J_\nu(x)$ for $x>0$ and $\nu\in\C$. We define
\begin{equation}\label{eq:F}
F(\nu,x):=\nu E(\nu,x)+x\partial_xE(\nu,x)=\sum_{k=0}^{\infty}\frac{(\nu+2k)\,(-\tfrac{x^2}{4})^k}{k!\,\Gamma(\nu+k+1)} .
\end{equation}
It follows directly from the properties of $E$ that $F$ is also an entire function on $\C^2$ which is real for real arguments and
\begin{equation}\label{eq:FJ}
F(\nu,x) = \Bigl(\frac x2\Bigr)^{-\nu}xJ_\nu'(x) \qquad\text{for }x>0,\ \nu\in\C .
\end{equation}
In particular, for $x>0$ the zeros of $\nu\mapsto J_\nu'(x)$ are the zeros of $F(\cdot,x)$.

\begin{lemma}\label{lem:F}
The function $F$ has the following properties.
\begin{enumerate}[label=\textup{(\roman*)}]
\item $F(\nu,0)=1/\Gamma(\nu)$, which vanishes if and only if $\nu\in\{0,-1,-2,...\}$.
\item For $k\in\N$ and $x\in\C$,
\[
F(-k,x)=\Bigl(-\frac{x^2}{4}\Bigr)^{k}F(k,x).
\]
In particular, for every $l\in\Z$ the zeros of $F(l,\cdot)$ in $(0,\infty)$ are the positive zeros of $J_{|l|}'$.
\end{enumerate}
\end{lemma}

\begin{proof}
(i) is immediate from \eqref{eq:F}, since $\nu/\Gamma(\nu+1)=1/\Gamma(\nu)$. For
(ii) note that for $\nu=-k$ the terms in \eqref{eq:F} with index less than $k$ vanish, and shifting the index of summation by
$k$ gives the identity. The last assertion in (ii) then follows from \eqref{eq:FJ}. 
\end{proof}

We recall Bessel's equation \cite[(10.2.1)]{DLMF} which says that for $\nu\in\R$ the function $y=J_\nu$ satisfies 
\begin{align} \label{eq:besseleq}
(xy')'+\frac{x^2-\nu^2}{x} y=0  
\end{align}
on $(0,\infty)$. The coefficient $\frac{x^2-\nu^2}{x}$ is positive if $|\nu|<x$ and negative if $|\nu|>x$. Accordingly,
we call $\{(\nu,x):|\nu|<x\}$ the \emph{allowed region} and $\{(\nu,x):|\nu|>x\}$ the \emph{forbidden region}.

Instead of analyzing the zero curves of $F$ directly, we realize them as eigenvalues of Jacobi operators and deduce their properties from these operators.

\subsection{A Jacobi operator}\label{sec:jacobiB}

Let $x\geq 0$. On $\ell^2(\N_0)$ we consider the Jacobi operator $S_x$ given by
\begin{equation}\label{eq:Sx}
\begin{aligned}
(S_xu)_0&=\tfrac{x}{\sqrt2} u_1,\\
(S_xu)_1&=\tfrac{x}{\sqrt2} u_0-u_1+\tfrac x2 u_2,\\
(S_xu)_k&=\tfrac x2 u_{k-1}-k u_k+\tfrac x2 u_{k+1},\qquad k\ge2,
\end{aligned}
\end{equation}
with domain $\{u\in\ell^2(\N_0):(ku_k)_{k\in\N_0}\in\ell^2(\N_0)\}$. The operator $S_x$ arises from the operator $T_x$ of
\cite[Section~6.1]{Baur} by adding the row and the column with index $0$. We have $S_x=S_0+xK$, where
$S_0=-\mathrm{diag}(0,1,2,...)$ and $K$ is the symmetric operator whose only non-zero matrix entries are
$K_{01}=K_{10}=\frac1{\sqrt2}$ and $K_{k,k+1}=K_{k+1,k}=\frac12$ for $k\ge1$. For real $u\in\ell^2(\N_0)$,
\[
|\langle Ku,u\rangle|\le\sqrt2\,|u_0||u_1|+\sum_{k=1}^\infty|u_k||u_{k+1}|\le u_0^2+\tfrac12u_1^2+\tfrac12\sum_{k=1}^\infty(u_k^2+u_{k+1}^2)=\Vert u \Vert^2,
\]
so $\|K\|\le1$. Hence $S_x$ is self-adjoint, bounded from above, and has compact resolvent. Furthermore, if $x>0$ and $S_xu=\mu u$ with $u\ne0$, then $u_0\neq0$, since otherwise the recursion forces $u=0$. Consequently all eigenvalues of $S_x$ are simple. The following proofs are as in \cite[Section~6.1]{Baur}.

\begin{proposition}\label{prop:jacobiB}
Let $x>0$.
\begin{enumerate}[label=\textup{(\roman*)}]
\item The eigenvalues of $S_x$ are precisely the zeros of $\nu\mapsto J_\nu'(x)$, $\nu\in\C$. In particular, all zeros are real, simple and they form a decreasing sequence $\nu_1'(x)>\nu_2'(x)>...$ which tends to $-\infty$.
\item For all $\nu\in\R$,
\begin{equation}\label{eq:wronskiB}
J_\nu(x)\,\partial_\nu(xJ_\nu'(x))-xJ_\nu'(x)\,\partial_\nu J_\nu(x)=J_\nu(x)^2+2\sum_{k=1}^{\infty}J_{\nu+k}(x)^2 .
\end{equation}
At any zero of $\nu\mapsto J_\nu'(x)$ it holds $J_\nu(x)\neq0$ and $\partial_\nu J_\nu'(x)\neq0$.
\item Extend $\nu_m'$ at zero by $\nu_m'(0):=-(m-1)$. Then 
$$|\nu_m'(x)-\nu_m'(x')|\le|x-x'|, \qquad x,x'\ge0,$$ 
for all $m\in\N$. In particular, $|\nu_m'(x)+m-1|\le x$. Furthermore, each $\nu_m'$ is real-analytic on $(0,\infty)$ with
\begin{equation}\label{eq:slopeB}
\frac{d}{ dx}\nu_m'(x)=\frac{(x^2-\nu^2)J_\nu(x)^2}{x (J_\nu(x)^2+2\sum_{k=1}^{\infty}J_{\nu+k}(x)^2)}\Bigg|_{\nu=\nu_m'(x)} .
\end{equation}
\end{enumerate}
\end{proposition}

\begin{proof}
(i) For $\nu \in \C$ we put
\begin{equation}\label{eq:vnu}
u(\nu):=\bigl(\tfrac{1}{\sqrt2}J_\nu(x),\,J_{\nu+1}(x),\,J_{\nu+2}(x),\,...\bigr).
\end{equation}
As in \cite[Section~6]{Baur} this sequence decays faster than any exponential, since $J_{\nu+k}(x)\sim(x/2)^{\nu+k}/\Gamma(\nu+k+1)$ as $k\to\infty$. Hence, $u(\nu)$ lies in the domain of $S_x$ and is not identically zero. By Bessel recurrence relations \cite[(10.6.1),(10.6.2)]{DLMF},
\begin{align*}
   ((S_x-\nu) u(\nu))_0&=\frac{1}{\sqrt2}(xJ_{\nu+1}(x)-\nu J_\nu(x)) = -\frac1{\sqrt2}xJ_\nu'(x) \\
   ((S_x-\nu) u(\nu))_k&=\frac x2(J_{\nu+k-1}(x)+J_{\nu+k+1}(x))-(\nu+k)J_{\nu+k}(x)=0, \qquad k \geq 1,
\end{align*}
i.e.
\begin{equation}\label{eq:jacobiB}
(S_x-\nu) u(\nu)=-\tfrac{1}{\sqrt2} xJ_\nu'(x) e_0 .
\end{equation}
Thus every zero of $\nu\mapsto J_\nu'(x)$ is an eigenvalue of the self-adjoint operator $S_x$ and as such real. Conversely, let $\mu \in \R$ be an eigenvalue of $S_x$
with a real eigenvector $u$. By the symmetry of $S_x$ and \eqref{eq:jacobiB},
$0=\langle(S_x-\mu)u,u(\mu)\rangle=-\frac1{\sqrt2}xJ_\mu'(x)\,u_0$, and $u_0\neq0$, so
$J_\mu'(x)=0$. Since $S_x$ is bounded from above and has compact resolvent, its eigenvalues form a sequence which tends to
$-\infty$. Simplicity follows from (ii).

(ii) Let $\nu\in\R$. We differentiate \eqref{eq:jacobiB} with respect to
$\nu$, which gives 
$$(S_x-\nu)\partial_\nu u(\nu)-u(\nu)=-\tfrac{1}{\sqrt2} \partial_\nu(xJ_\nu'(x))\,e_0,$$ 
where $\partial_\nu u(\nu)$ lies again in the domain of $S_x$. Taking
the inner product with $u(\nu)$ and using the symmetry of $S_x$ and \eqref{eq:jacobiB}, we obtain
\[
-\tfrac12 xJ_\nu'(x)\,\partial_\nu J_\nu(x)-\Vert u(\nu)\Vert^2=\langle\partial_\nu u(\nu),(S_x-\nu)u(\nu)\rangle-\Vert u(\nu)\Vert^2
=-\tfrac12 \partial_\nu(xJ_\nu'(x)) \, J_\nu(x),
\]
which gives \eqref{eq:wronskiB} after rearranging. At a zero of $\nu\mapsto J_\nu'(x)$ the left-hand side of \eqref{eq:wronskiB} reduces to
$J_\nu(x)\,x\partial_\nu J_\nu'(x)$ and the right-hand side is positive, so $J_\nu(x)\neq0$ and $\partial_\nu J_\nu'(x)\neq0$. 

(iii) The eigenvalues of $S_0$ are $0,-1,-2,...$\,. Since $S_x-S_{x'}=(x-x')K$ and $\|K\|\le1$, the min-max principle
\cite[Theorem~XIII.1]{ReedSimon} gives the Lipschitz estimate. Let $x_0>0$ and $\nu_0:=\nu_m'(x_0)$. By
\eqref{eq:FJ} and (ii), $F(\nu_0,x_0)=0$ and $\partial_\nu F(\nu_0,x_0)=(\frac{x_0}{2})^{-\nu_0}\,\partial_\nu(xJ_\nu'(x))\neq0$ at
$(\nu_0,x_0)$. By the implicit function theorem, the zero set of $F$ near $(\nu_0,x_0)$ is the graph of a real-analytic function
of $x$, which coincides with $\nu_m'$ near $x_0$ since $\nu_m'$ is continuous. Hence $\nu_m'$ is real-analytic with derivative
$-\partial_xF/\partial_\nu F$. On the zero set of $F$, \eqref{eq:FJ} and Bessel's equation give
$\partial_xF=(\frac x2)^{-\nu}(xJ_\nu')'=-(\frac x2)^{-\nu}\frac{x^2-\nu^2}{x}J_\nu$, and \eqref{eq:wronskiB} gives
$\partial_\nu F=(\frac x2)^{-\nu}\,2\Vert u(\nu)\Vert^2/J_\nu$. Combining both partial derivatives of $F$ proves \eqref{eq:slopeB}.
\end{proof}

We are not aware of a reference for the identity \eqref{eq:wronskiB} or for the properties of the zeros of $\nu\mapsto J_\nu'(x)$ in Proposition~\ref{prop:jacobiB}. For the zeros of $\nu\mapsto J_\nu(x)$ we refer to \cite{Baur} and the references given there. For $\nu=0$ the identity \eqref{eq:wronskiB} reduces to the classical formula \cite[(10.23.3)]{DLMF}
$$J_0(x)^2+2\sum_{k\ge1}J_k(x)^2=1.$$

\subsection{Zeros at integer orders lie in the allowed region}

The key to the counting argument is the following classical fact. We include a proof, since it is short
and exhibits the role of the integrality of the order.

\begin{lemma}\label{lem:allowedB}
Let $l\in\Z$ and $t>0$ with $J_l'(t)=0$. Then $t>|l|$.
\end{lemma}

\begin{proof}
For $l=0$ there is nothing to prove. Let $l\neq0$ and suppose there is $t\le|l|$ so that $J_l'(t)=0$. We multiply Bessel's
equation \eqref{eq:besseleq} by $y=J_l$ and integrate by parts. Since $x^2-l^2\le0$ on $(0,t]$, this gives for any $s\in (0,t)$
\begin{equation}\label{eq:energyB}
\int_s^tx y'(x)^2\,\dd x=-s y'(s) y(s)+\int_s^t\frac{x^2-l^2}{x}\,y(x)^2\,\dd x\le-s y'(s) y(s) .
\end{equation}
As $J_l=(\pm1)^lJ_{|l|}$ for $l\in\Z$, we have $y(x)=O(x^{|l|})$ and $xy'(x)=O(x^{|l|})$ as $x\searrow0$. Hence the right-hand
side of \eqref{eq:energyB} tends to $0$ as $s\searrow0$, and we conclude that $y'=0$ on $(0,t]$. This is a contradiction, since $J_l$
is a real-analytic function on $(0,\infty)$ which is not constant.
\end{proof}

We combine Proposition~\ref{prop:jacobiB} and Lemma~\ref{lem:allowedB} with the results of Section~\ref{sec:crossing}. Here and
in the following, $\delta_{kl}$ denotes the Kronecker delta.

\begin{proposition}\label{prop:crossB}
Let $\nu_m'\colon[0,\infty)\to\R$ be the functions from Proposition~\ref{prop:jacobiB}.
\begin{enumerate}[label=\textup{(\roman*)}]
\item If $t>0$ and $\nu_m'(t)\in\Z$, then $\frac{d}{d x}\nu_m'(x)|_{x=t}>0$.
\item $\nu_1'(x)>0$ for all $x>0$. 
\item If $m\ge2$, then $\nu_m'(x)<-(m-1)$ for all $x\in(0,m-1]$.
\item $\nu_m'(x)>-m$ for all $x>0$.
\item For every $x>0$,
\[
\#\bigl\{t\in(0,x):\nu_m'(t)\in\Z\bigr\}=\bigl\lceil\nu_m'(x)\bigr\rceil+m-1-\delta_{m1}.
\]
\end{enumerate}
\end{proposition}

\begin{proof}
(i) Let $l:=\nu_m'(t)\in\Z$. Then $J_l'(t)=0$, hence $t>|l|$ by Lemma~\ref{lem:allowedB} and $J_l(t)\neq0$ by
Proposition~\ref{prop:jacobiB}\,(ii), and the claim follows from \eqref{eq:slopeB}.

(ii) The largest eigenvalue of $S_x$ is $\nu_1'(x)$ and hence by the variational principle $\nu_1'(x) \geq \langle S_xe_0,e_0\rangle=0$. Since $\nu_m'(x)<\nu_1'(x)$ for any $m\geq 2$, equality would imply that
$e_0$ is an eigenvector of $S_x$, which is not the case since $S_xe_0=\frac{x}{\sqrt2}e_1$.

(iii) Let $m\ge2$. For $0<x<\frac{m-1}{2}$ we have
$\nu_m'(x)\le-(m-1)+x<-x$ by Proposition~\ref{prop:jacobiB}\,(iii), hence $x^2-\nu_m'(x)^2<0$ and
$\frac{d}{d x}\nu_m'(x)<0$ by \eqref{eq:slopeB} and Proposition~\ref{prop:jacobiB}\,(ii). As $\nu_m'$ is continuous at $0$,
this gives $\nu_m'(x)<\nu_m'(0)=-(m-1)$ for $0<x<\frac{m-1}2$. By the intermediate value theorem, a point $x>0$ with
$\nu_m'(x)\ge-(m-1)$ exists only if there is $t\in(0,x]$ with $\nu_m'(t)=-(m-1)$. For such a $t$ we
have $J_{-(m-1)}'(t)=0$ and therefore Lemma~\ref{lem:allowedB} implies $t>m-1$. Hence $\nu_m'(x)<-(m-1)$ for all $x\in(0,m-1]$.

(iv) and (v). By Proposition~\ref{prop:jacobiB}\,(iii) and by (i), the function $b=\nu_m'$ satisfies the assumptions of
Corollary~\ref{cor:crossing} with $b_0=-(m-1)$. By (ii) and (iii), part (i) of the corollary applies if $m=1$ and part (ii) applies if
$m\ge2$. This gives $\nu_m'(x)>-m$ for $x>0$ and $m\ge2$, while $\nu_1'(x)>0$ for $x>0$, and the formula in (v).
\end{proof}

By Proposition~\ref{prop:crossB}\,(iii) and (iv),
\begin{equation}\label{eq:tail}
-m<\nu_m'(x)<-(m-1)\qquad\text{for all }x>0\text{ and all integers }m\ge x+1 .
\end{equation}

\subsection{The sum rule}

Similar to the alternative proof of the sum rule for the zeros of $\nu\mapsto J_\nu(x)$ in \cite{Baur}, the Jacobi operator $S_x$ leads to a short proof of a corresponding sum rule for the zeros of $\nu\mapsto J_\nu'(x)$.

\begin{lemma}\label{lem:sumrule}
For every $x>0$,
\begin{equation}\label{eq:sumruleN}
\sum_{m=1}^{\infty} (\nu_m'(x)+m-1 )=\frac{x^2}{4} ,
\end{equation}
where the series converges absolutely.
\end{lemma}

\begin{proof}
Let $x>0$. By the proof of Proposition~\ref{prop:jacobiB}\,(i), for every
$m\in\N$ the vector $u(\nu_m'(x))$ is an eigenvector of $S_x$ for the eigenvalue $\nu_m'(x)$. Define the normalized eigenvectors \[
\hat u_m(x):=\frac{u(\nu_m'(x))}{\|u(\nu_m'(x))\|},\qquad m\in\N.
\]
Since $S_x$ is self-adjoint with compact resolvent and its eigenvalues are simple, the vectors $\hat u_m(x)$, $m\in\N$, form an orthonormal basis of $\ell^2(\N_0)$. The component of $u(\nu)$ with index $0$ is $\frac1{\sqrt2}J_\nu(x)$, so \eqref{eq:slopeB} can be written as
\begin{equation}\label{eq:slopeB2}
\frac{d}{d x}\nu_m'(x)=\frac{x^2-(\nu_m'(x))^2}{x} (\hat u_m(x))_0^2 =\frac{x^2-(\nu_m'(x))^2}{x} |\langle e_0, \hat u_m(x)\rangle|^2 .
\end{equation}
Since $S_x e_0=\frac{x}{\sqrt2}\,e_1$, Parseval's identity for the vectors $e_0$ and $S_x e_0$ reads
\begin{align*}
\sum_{m=1}^{\infty} |\langle e_0, \hat u_m(x)\rangle|^2 &= \Vert e_0 \Vert^2=1 , \\
\sum_{m=1}^{\infty}\nu_m'(x)^2 |\langle e_0, \hat u_m(x)\rangle|^2&=\Vert S_x e_0 \Vert ^2=\frac{x^2}{2} .
\end{align*}
Together with \eqref{eq:slopeB2} we obtain
\begin{align}\begin{split}\label{eq:sumslopes}
\sum_{m=1}^{\infty}\bigg|\frac{d}{d x}\nu_m'(x)\bigg|&\le\frac1x\Bigl(x^2+\frac{x^2}{2}\Bigr)=\frac{3x}{2}, \\
\sum_{m=1}^{\infty}\frac{d}{d x}\nu_m'(x)&=\frac1x\Bigl(x^2-\frac{x^2}{2}\Bigr)=\frac x2 .
\end{split}
\end{align}
By Proposition~\ref{prop:jacobiB}\,(iii), each $\nu_m'$ is Lipschitz continuous on $[0,x]$ with $\nu_m'(0)=-(m-1)$, and therefore
\[
\nu_m'(x)+m-1=\int_0^x\frac{d}{d t}\nu_m'(t)\,\dd t,\qquad m\in\N .
\]
By the first relation in \eqref{eq:sumslopes}, $\sum_{m=1}^\infty|\nu_m'(x)+m-1|\le\int_0^x\frac{3t}{2}\,\dd t<\infty$. Thus the series in
\eqref{eq:sumruleN} converges absolutely, and by Fubini's theorem the summation over $m$ can be carried out under the integral
sign. The second relation in \eqref{eq:sumslopes} then gives 
$$\sum_{m=1}^\infty(\nu_m'(x)+m-1)=\int_0^x \sum_{m=1}^{\infty}\frac{d}{d t}\nu_m'(t)\,\dd t =\int_0^x\frac t2\,\dd t=\frac{x^2}{4}.$$
\end{proof}

In contrast to the sum rule $\sum_{m=1}^\infty (\nu_m(x)+m)=\frac{x^2}4$ of \cite[Lemma~4.4]{Baur}, in which all terms are positive, the terms of \eqref{eq:sumruleN} with $m\ge x+1$ are negative.

\section{The Neumann Weyl formula and P\'olya's inequality}\label{sec:weyl}

\begin{proof}[Proof of Theorem \ref{thm:weylN}]
Let $R>0$, $\mu>0$ and $x=R\sqrt\mu$. By separation of variables in polar coordinates, the
eigenvalues of the Neumann Laplacian on $D_R$, counted with multiplicity, are the number $0$, with constant eigenfunction, and the
numbers $t^2/R^2$, where $l\in\Z$ and $t$ runs through the positive zeros of $J_{|l|}'$. By Lemma~\ref{lem:F}\,(ii), these are the
zeros of $F(l,\cdot)$ in $(0,\infty)$. Hence
\begin{equation}\label{eq:NNall}
N_<(\mu,\tilde H_0^{D_R})=1+\sum_{l\in\Z}\#\{t\in(0,x):F(l,t)=0\}.
\end{equation}
By \eqref{eq:FJ} and Proposition~\ref{prop:jacobiB}\,(i), for $t>0$ and $l\in\Z$ we have $F(l,t)=0$ if and only if $\nu_m'(t)=l$
for some $m\in\N$, and this $m$ is unique. Interchanging the order of counting and applying Proposition~\ref{prop:crossB}\,(v),
we obtain
\[
N_<(\mu,\tilde H_0^{D_R})=1+\sum_{m=1}^{\infty}\#\{t\in(0,x):\nu_m'(t)\in\Z\}=\sum_{m=1}^{\infty}\Bigl(\bigl\lceil\nu_m'(x)\bigr\rceil+m-1\Bigr).
\]
All terms of the last series are non-negative, since $\nu_1'(x)>0$ and $\nu_m'(x)>-m$ by Proposition~\ref{prop:crossB}, and by \eqref{eq:tail} the terms with
$m\ge x+1$ vanish. This proves the first identity in \eqref{eq:weylN}. The second one follows from \eqref{eq:ceil} and the sum rule
\eqref{eq:sumruleN}. Indeed,
\begin{align*}
 \sum_{m=1}^{\infty}\Bigl(\bigl\lceil\nu_m'(x)\bigr\rceil+m-1\Bigr)
&=\sum_{m=1}^{\infty}(\nu_m'(x)+m-1)+\sum_{m=1}^{\infty}\bigl\{-\nu_m'(x)\bigr\}\\
&=\frac{|D_R|}{4\pi}\mu+\sum_{m=1}^{\infty}\bigl\{-\nu_m'(R\sqrt\mu)\bigr\}.   
\end{align*}
\end{proof}

\begin{proof}[Proof of Corollary \ref{cor:polyaN}]
Let $\mu>0$ and $x=R\sqrt\mu$. By \eqref{eq:tail}, we have for all integers $m\ge x+1$ that $\{-\nu_m'(x)\}=-(m-1)-\nu_m'(x)>0$. Hence
the last series in \eqref{eq:weylN} is strictly positive, which gives the strict Neumann P{\'o}lya inequality. 
\end{proof}

\section{Zeros of the polynomials \texorpdfstring{$Q_j$}{Qj} as functions of \texorpdfstring{$z$}{z}}\label{sec:Q}

This section is parallel to Section~\ref{sec:bessel}. The polynomial $P_j$ defined
below takes the role of $E$, the polynomial $Q_j$ takes the role of $F$, and the parameter $\beta$ takes the role of the order $\nu$. The Jacobi operator $S_x$ is replaced
by a finite Jacobi matrix, and the sum rule of Lemma~\ref{lem:sumrule} is replaced by Vieta's formula \eqref{eq:vietaQ}.

\subsection{The polynomials \texorpdfstring{$P_j$}{Pj} and \texorpdfstring{$Q_j$}{Qj}}

As in \cite[Section~2]{Baur}, we put for $j\in\N_0$ and $(\beta,z)\in\C^2$
\begin{equation}\label{eq:Pj}
P_j(\beta,z):=j! \, L_j^{(\beta)}(z)=\sum_{i=0}^{j}\binom{j}{i}(\beta+i+1)_{j-i}\,(-z)^i ,
\end{equation}
where $(c)_k=c(c+1)\cdots(c+k-1)$ for $k\in\N$ and $(c)_0=1$ denotes the Pochhammer symbol. Thus $P_0\equiv1$, and in addition we set $P_{-1}:=0$. For fixed $z$, the function $\beta\mapsto P_j(\beta,z)$ is a monic
polynomial of degree $j$, and by \cite[Lemma~2.1]{Baur}, for $k\in\{1,...,j\}$,
\begin{equation}\label{eq:negparam}
P_j(-k,z)=(-z)^k\,P_{j-k}(k,z).
\end{equation}
In accordance with \eqref{eq:Qj_intro} we define for $j\in\N_0$ and $(\beta,z)\in\C^2$
\begin{equation}\label{eq:Qj}
Q_j(\beta,z):=2z \partial_zP_j(\beta,z)+(\beta-z) P_j(\beta,z) .
\end{equation}
The function $Q_j$ is a polynomial in $\beta$ and $z$ with real coefficients. For fixed $z$ the function $\beta\mapsto Q_j(\beta,z)$ is a monic polynomial of degree $j+1$ and for fixed $\beta$ the function $z\mapsto Q_j(\beta,z)$ is a polynomial of degree $j+1$ with leading coefficient $(-1)^{j+1}$. 

\begin{lemma}\label{lem:alg}
Let $j\in\N_0$ and $(\beta,z)\in\C^2$. The polynomials $P_j$ and $Q_j$ have the following properties.
\begin{enumerate}[label=\textup{(\roman*)}]
\item $\partial_zP_j(\beta,z)=-j P_{j-1}(\beta+1,z)$.
\item $P_{j+1}(\beta-1,z)+jz P_{j-1}(\beta+1,z)=(\beta-z)\,P_j(\beta,z)$.
\item $Q_j(\beta,0)=(\beta)_{j+1}$, which vanishes if and only if $\beta\in\{0,-1,...,-j\}$.
\item For $k\in\{1,...,j\}$,
\[
Q_j(-k,z)=(-z)^k\,Q_{j-k}(k,z).
\]
\end{enumerate}
\end{lemma}

\begin{proof}
(i) By \eqref{eq:Pj}, the coefficient of $(-z)^i$ in $\partial_zP_j(\beta,z)$ is
$-(i+1)\binom{j}{i+1}(\beta+i+2)_{j-i-1}=-j\binom{j-1}{i}((\beta+1)+i+1)_{(j-1)-i}$ for $0\le i\le j-1$.

(ii) We compare the coefficients of $(-z)^i$ on both sides for $0\le i\le j+1$, where binomial coefficients with a negative lower index are
understood to be zero. For $i=j+1$ both coefficients are equal to $1$. For $0\le i\le j$ the coefficient on the left-hand side is
$$\binom{j+1}{i}(\beta+i)_{j+1-i}-j\binom{j-1}{i-1}(\beta+i+1)_{j-i},$$ 
and the coefficient on the right-hand side is
$$\beta\binom ji(\beta+i+1)_{j-i}+\binom{j}{i-1}(\beta+i)_{j+1-i}.$$
Since $(\beta+i)_{j+1-i}=(\beta+i)(\beta+i+1)_{j-i}$,
$\binom{j+1}{i}-\binom{j}{i-1}=\binom ji$ and $j\binom{j-1}{i-1}=i\binom ji$, they are the same.

(iii) is immediate from \eqref{eq:Qj}, since $P_j(\beta,0)=(\beta+1)_j$ by \eqref{eq:Pj}.

(iv) By \eqref{eq:negparam}, $2z \partial_zP_j(-k,z)=(-z)^k(2k P_{j-k}(k,z)+2z\partial_zP_{j-k}(k,z))$. Inserting this and
\eqref{eq:negparam} into \eqref{eq:Qj} gives
$$Q_j(-k,z)=(-z)^k (2z \partial_zP_{j-k}(k,z)+(k-z) P_{j-k}(k,z))=(-z)^k Q_{j-k}(k,z).$$
\end{proof}

The identities (i) and (ii) are classical relations between Laguerre polynomials of neighbouring degrees and parameters, compare
\cite[\S5.1]{Szego}. They take the role of the recurrence relations \cite[(10.6.1),(10.6.2)]{DLMF} for Bessel functions.

For $\beta\in\R$ and $z>0$ we put
\begin{equation}\label{eq:f}
f_{j,\beta}(z):=z^{\beta/2}e^{-z/2}P_j(\beta,z).
\end{equation}
The function $f_{j,\beta}$ takes the role of the Bessel function $J_\nu$. By \eqref{eq:Qj} and \eqref{eq:f},
\begin{equation}\label{eq:fQ}
Q_j(\beta,z) = z^{-\beta/2}e^{z/2}\,2zf_{j,\beta}'(z) \qquad\text{for }z>0,\ \beta\in\R .
\end{equation}
In particular, for $\beta\in\R$ the zeros of $Q_j(\beta,\cdot)$ in $(0,\infty)$ are the zeros of $f_{j,\beta}'$. The counterpart of Bessel's equation \eqref{eq:besseleq} is the following differential equation. Let
\begin{equation}\label{eq:Lambda}
\Lambda_j(\beta,z):=(4j+2)z-(z-\beta)^2 .
\end{equation}
Then for $\beta\in\R$ the function $y=f_{j,\beta}$ satisfies
\begin{align} \label{eq:fode}
(zy')'+\frac{\Lambda_j(\beta,z)}{4z}\, y=0
\end{align}
on $(0,\infty)$. To see this, we recall from \cite[Lemma~2.1]{Baur} that for every $\beta\in\R$ the function $y=P_j(\beta,\cdot)$ satisfies the differential equation
\begin{equation}\label{eq:Pode}
zy''+(\beta+1-z)y'+jy=0 .
\end{equation}
Differentiating \eqref{eq:Qj} and
eliminating $z \partial_z^2P_j$ with the help of \eqref{eq:Pode}, we obtain
\[
\partial_zQ_j=2\partial_zP_j+2z\partial_z^2P_j+(\beta-z)\partial_zP_j-P_j=(z-\beta)\partial_zP_j-(2j+1)P_j .
\]
We multiply by $2z$ and insert $2z \partial_zP_j=Q_j-(\beta-z)P_j$, which gives
$$2z \partial_zQ_j=(z-\beta)Q_j-\Lambda_jP_j.$$ 
Since
$2z\partial_z(z^{\beta/2}e^{-z/2})=(\beta-z)z^{\beta/2}e^{-z/2}$, it follows together with \eqref{eq:fQ} that
\[
4z(zf_{j,\beta}')'=2z\,\partial_z(z^{\beta/2}e^{-z/2}Q_j)=z^{\beta/2}e^{-z/2}((\beta-z)Q_j+2z\,\partial_zQ_j)
=-\Lambda_jf_{j,\beta} ,
\]
which is \eqref{eq:fode}. Equation \eqref{eq:fode} is the radial eigenvalue equation for the magnetic Laplacian with constant magnetic field at the Landau level $(2j+1)B$, see
Section~\ref{sec:magnetic}. The coefficient $\frac{\Lambda_j(\beta,z)}{4z}$ is positive if $\Lambda_j(\beta,z)>0$ and negative if $\Lambda_j(\beta,z)<0$. We call $\{(\beta,z):z>0,\ \Lambda_j(\beta,z)>0\}$ the \emph{allowed region} and $\{(\beta,z):z>0,\ \Lambda_j(\beta,z)<0\}$ the \emph{forbidden region}. For fixed $\beta$, the function
$\Lambda_j(\beta,\cdot)$ is a concave quadratic polynomial.

Instead of analyzing the zero curves of $Q_j$ directly, we again realize them as eigenvalues of Jacobi matrices and deduce their properties from these matrices.

\subsection{A Jacobi matrix}\label{sec:jacobiQ}

Let $j\in\N_0$ and $z\ge0$. We consider the real symmetric tridiagonal matrix $\cS_j(z)\in \R^{(j+1)\times (j+1)}$, with
rows and columns indexed by $0,1,...,j$, given by
\begin{equation}\label{eq:Sj}
\cS_j(z):=\begin{pmatrix}
z & a_0 & & & \\
a_0 & z-1 & a_1 & & \\
 & a_1 & z-2 & \ddots & \\
 & & \ddots & \ddots & a_{j-1}\\
 & & & a_{j-1} & z-j
\end{pmatrix},
\end{equation}
where $a_0:=\sqrt{2jz}$ and $a_k:=\sqrt{(j-k)z}$ for $1\le k\le j-1$, so that $\cS_0(z)=(z)$. The matrix $\cS_j(z)$ is the finite counterpart of the Jacobi operator $S_x$, and we will see that its form is suggested by the three-term relation of
Lemma~\ref{lem:alg}\,(ii). Since $\cS_j(z)$ is real and symmetric, its eigenvalues are real. Furthermore, if $z>0$ and $\cS_j(z)u=\mu u$ with $u\ne0$, then $u_0\neq0$, since $a_k\neq0$ for $0\le k\le j-1$ and otherwise the recursion forces $u=0$. Consequently all eigenvalues of $\cS_j(z)$ are simple. The following proofs are parallel to the proofs given in Section~\ref{sec:jacobiB}.

\begin{proposition}\label{prop:jacobiQ}
Let $j\in\N_0$ and $z>0$.
\begin{enumerate}[label=\textup{(\roman*)}]
\item The eigenvalues of $\cS_j(z)$ are precisely the zeros of $\beta\mapsto Q_j(\beta,z)$, $\beta\in\C$, and $Q_j(\beta,z)=\det(\beta-\cS_j(z))$. In particular, all zeros are real, simple and we can sort them in decreasing order and denote them by
\[
\beta_1(z)>\beta_2(z)>...>\beta_{j+1}(z) .
\]
\item For all $\beta\in\R$,
\begin{align}
\begin{split}\label{eq:wronskiQ}
  &P_j(\beta,z)\partial_\beta Q_j(\beta,z)-Q_j(\beta,z)\partial_\beta P_j(\beta,z)\\
&\qquad =P_j(\beta,z)^2+2\sum_{k=1}^{j}\frac{j!}{(j-k)!}\,z^k\,P_{j-k}(\beta+k,z)^2 .  
\end{split}
\end{align}
 At any zero of $\beta\mapsto Q_j(\beta,z)$ it holds $P_j(\beta,z)\neq0$ and $\partial_\beta Q_j(\beta,z)\neq0$.
\item Extend $\beta_m$ at zero by $\beta_m(0):=-(m-1)$. Then $\beta_m$ is continuous on $[0,\infty)$. Furthermore, each $\beta_m$ is real-analytic on $(0,\infty)$ with
\begin{equation}\label{eq:slopeQ}
\frac{d}{dz}\beta_m(z)=\frac{\Lambda_j(\beta,z)P_j(\beta,z)^2}{2z(P_j(\beta,z)^2+2\sum_{k=1}^{j}\frac{j!}{(j-k)!}z^kP_{j-k}(\beta+k,z)^2)}\Bigg|_{\beta=\beta_m(z)} .
\end{equation}
\end{enumerate}
\end{proposition}

\begin{proof}
(i) Let $z>0$. For $\beta\in\C$ let $u(\beta)\in\C^{j+1}$ be the vector with components 
\begin{equation}
\begin{split}\label{eq:vj}
u_k(\beta)&:=c_k P_{j-k}(\beta+k,z),\qquad 0\le k\le j,\\
\text{where } \qquad c_0&:=1,\quad c_k:=\bigg(\frac{2j!}{(j-k)!}\,z^k\bigg)^{1/2},\qquad 1\le k\le j .    
\end{split}
\end{equation}
This vector is not identically zero, since $u_j(\beta)=c_j\neq0$. By definition of $a_k$ and $c_k$,
\begin{equation}\label{eq:weights}
\begin{split}
     a_0c_1&=2jz, \\
     a_{k-1}c_{k-1}&=c_k, \qquad\qquad\qquad\;\;\, 1\le k\le j, \\
     a_kc_{k+1}&=(j-k)zc_k, \qquad\quad 1\le k\le j-1.
\end{split}
\end{equation}
With these identities, \eqref{eq:Qj} and the relations of Lemma~\ref{lem:alg}\,(i) and (ii), the latter applied with $j-k$ and $\beta+k$ in place of $j$ and $\beta$,
\begin{align*}
   ((\cS_j(z)-\beta) u(\beta))_0&=(z-\beta)P_j(\beta,z)+2jz P_{j-1}(\beta+1,z) = -Q_j(\beta,z), \\
   ((\cS_j(z)-\beta) u(\beta))_k&=c_k\Bigl(P_{j-k+1}(\beta+k-1,z)+(z-k-\beta) P_{j-k}(\beta+k,z)\\
   &\qquad\quad+(j-k)z P_{j-k-1}(\beta+k+1,z)\Bigr)=0, \qquad 1\le k \le j,
\end{align*}
i.e.
\begin{equation}\label{eq:jacobiQ}
(\cS_j(z)-\beta)\, u(\beta)=-Q_j(\beta,z) e_0 .
\end{equation}
Thus every zero of $\beta\mapsto Q_j(\beta,z)$ is an eigenvalue of the symmetric matrix $\cS_j(z)$ and as such real. Conversely, let $\mu \in \R$ be an eigenvalue of $\cS_j(z)$
with a real eigenvector $u$. By the symmetry of $\cS_j(z)$ and \eqref{eq:jacobiQ},
$0=\langle(\cS_j(z)-\mu)u,u(\mu)\rangle=-Q_j(\mu,z)\,u_0$, and $u_0\neq0$, so
$Q_j(\mu,z)=0$. Since the eigenvalues of $\cS_j(z)$ are simple, there are $j+1$ of them, and since $\beta \mapsto Q_j(\beta,z)$ is a monic polynomial of degree $j+1$, all its zeros are simple and it coincides with
the characteristic polynomial of $\cS_j(z)$.

(ii) Let $\beta\in\R$. The components of $u(\beta)$ are polynomials in $\beta$. We differentiate \eqref{eq:jacobiQ} with respect to
$\beta$, which gives
\[
(\cS_j(z)-\beta) \partial_\beta u(\beta)-u(\beta)=-\partial_\beta Q_j(\beta,z) e_0 .
\]
Taking
the inner product with the real vector $u(\beta)$ and using the symmetry of $\cS_j(z)$ and \eqref{eq:jacobiQ}, we obtain
\begin{align*}
    -Q_j(\beta,z) \partial_\beta P_j(\beta,z)-\Vert u(\beta) \Vert^2&=\langle\partial_\beta u(\beta),(\cS_j(z)-\beta)u(\beta)\rangle-\Vert u(\beta)\Vert^2\\
&=-\partial_\beta Q_j(\beta,z) P_j(\beta,z) ,
\end{align*}
which gives \eqref{eq:wronskiQ} after rearranging, since $\Vert u(\beta) \Vert^2$ is precisely the right-hand side of \eqref{eq:wronskiQ}. At a zero of $\beta\mapsto Q_j(\beta,z)$ the left-hand side of \eqref{eq:wronskiQ} reduces to
$P_j(\beta,z) \partial_\beta Q_j(\beta,z)$ and the right-hand side is positive, so $P_j(\beta,z)\neq0$ and $\partial_\beta Q_j(\beta,z)\neq0$.

(iii) The entries of $\cS_j(z)$ depend continuously on $z\in[0,\infty)$. By the min-max principle, the ordered eigenvalues of a symmetric matrix are Lipschitz continuous functions of the matrix with respect to the operator norm. Hence the $m$-th largest eigenvalue of $\cS_j(z)$ depends continuously on $z\in[0,\infty)$, and for $z=0$ it is the $m$-th largest eigenvalue of $\cS_j(0)=\mathrm{diag}(0,-1,...,-j)$, which is $-(m-1)$. Thus $\beta_m$ is continuous on $[0,\infty)$. Let $z_0>0$ and $\beta_0:=\beta_m(z_0)$. By (ii), $Q_j(\beta_0,z_0)=0$ and $\partial_\beta Q_j(\beta_0,z_0)\neq0$. By the implicit function theorem, the zero set of $Q_j$ near $(\beta_0,z_0)$ is
the graph of a real-analytic function of $z$, which coincides with $\beta_m$ near $z_0$ since $\beta_m$ is continuous. Hence
$\beta_m$ is real-analytic with derivative $-\partial_zQ_j/\partial_\beta Q_j$. On the zero set of
$Q_j$, \eqref{eq:fQ} and the differential equation \eqref{eq:fode} give
$\partial_zQ_j=z^{-\beta/2}e^{z/2}\,2(zf_{j,\beta}')'=-\frac{\Lambda_j}{2z}P_j$, and \eqref{eq:wronskiQ} gives
$\partial_\beta Q_j=\Vert u(\beta)\Vert^2/P_j$. Combining both partial derivatives of $Q_j$ proves \eqref{eq:slopeQ}.
\end{proof}

\begin{figure}[t]
\centering
\begin{tikzpicture}[x=0.8cm,y=0.5cm]
\begin{scope}
\clip (-4.6,0) rectangle (10.4,11);
\fill[gray!18] (0,0) -- plot[domain=0:11,samples=90,variable=\t] ({\t-sqrt(14*\t)},{\t}) -- (-4.6,11) -- (-4.6,0) -- cycle;
\fill[gray!18] (0,0) -- plot[domain=0:11,samples=90,variable=\t] ({\t+sqrt(14*\t)},{\t}) -- (25,11) -- (25,0) -- cycle;
\end{scope}
\foreach \a in {-4,...,10} \draw[gray!50] (\a,0) -- (\a,11);
\draw[->] (-4.6,0) -- (11.0,0) node[right] {$\beta$};
\draw[->] (-4.6,0) -- (-4.6,11.9) node[above] {$z$};
\foreach \a in {-4,...,10} \draw (\a,0) -- (\a,-0.18) node[below,font=\small] {$\a$};
\foreach \y in {2,4,6,8,10} \draw (-4.6,\y) -- (-4.72,\y) node[left,font=\small] {$\y$};
\draw[dashed] (-4.6,4.4) -- (10.4,4.4) node[right,font=\small] {$z=\phi$};
\begin{scope}
\clip (-4.6,0) rectangle (10.4,11);
\draw[thick] plot coordinates {(0.0000,0.0000) (0.2991,0.0500) (0.5416,0.1000) (0.7549,0.1500) (0.9495,0.2000) (1.1307,0.2500) (1.3018,0.3000) (1.4648,0.3500) (1.6212,0.4000) (1.7720,0.4500) (1.9181,0.5000) (2.0600,0.5500) (2.1984,0.6000) (2.6623,0.7763) (3.0978,0.9525) (3.5119,1.1288) (3.9092,1.3051) (4.2929,1.4814) (4.6652,1.6576) (5.0278,1.8339) (5.3821,2.0102) (5.7291,2.1864) (6.0696,2.3627) (6.4042,2.5390) (6.7337,2.7153) (7.0585,2.8915) (7.3789,3.0678) (7.6953,3.2441) (8.0082,3.4203) (8.3176,3.5966) (8.6239,3.7729) (8.9273,3.9492) (9.2279,4.1254) (9.5260,4.3017) (9.8216,4.4780) (10.1150,4.6542) (10.4063,4.8305) (10.6955,5.0068) (10.9827,5.1831) (11.2682,5.3593) (11.5519,5.5356) (11.8339,5.7119) (12.1143,5.8881) (12.3932,6.0644) (12.6707,6.2407) (12.9468,6.4169) (13.2215,6.5932) (13.4950,6.7695) (13.7672,6.9458) (14.0382,7.1220) (14.3080,7.2983) (14.5768,7.4746) (14.8445,7.6508) (15.1112,7.8271) (15.3768,8.0034) (15.6415,8.1797) (15.9053,8.3559) (16.1682,8.5322) (16.4301,8.7085) (16.6913,8.8847) (16.9516,9.0610) (17.2111,9.2373) (17.4698,9.4136) (17.7278,9.5898) (17.9850,9.7661) (18.2415,9.9424) (18.4973,10.1186) (18.7524,10.2949) (19.0069,10.4712) (19.2607,10.6475) (19.5139,10.8237) (19.7664,11.0000)};
\draw[thick] plot coordinates {(-1.0000,0.0000) (-1.0923,0.0500) (-1.1175,0.1000) (-1.1080,0.1500) (-1.0783,0.2000) (-1.0361,0.2500) (-0.9861,0.3000) (-0.9310,0.3500) (-0.8726,0.4000) (-0.8118,0.4500) (-0.7495,0.5000) (-0.6861,0.5500) (-0.6220,0.6000) (-0.3928,0.7763) (-0.1621,0.9525) (0.0680,1.1288) (0.2968,1.3051) (0.5241,1.4814) (0.7499,1.6576) (0.9742,1.8339) (1.1970,2.0102) (1.4185,2.1864) (1.6388,2.3627) (1.8578,2.5390) (2.0757,2.7153) (2.2927,2.8915) (2.5086,3.0678) (2.7237,3.2441) (2.9379,3.4203) (3.1513,3.5966) (3.3639,3.7729) (3.5758,3.9492) (3.7871,4.1254) (3.9977,4.3017) (4.2078,4.4780) (4.4172,4.6542) (4.6261,4.8305) (4.8345,5.0068) (5.0424,5.1831) (5.2498,5.3593) (5.4568,5.5356) (5.6633,5.7119) (5.8694,5.8881) (6.0751,6.0644) (6.2804,6.2407) (6.4854,6.4169) (6.6900,6.5932) (6.8942,6.7695) (7.0981,6.9458) (7.3017,7.1220) (7.5050,7.2983) (7.7080,7.4746) (7.9107,7.6508) (8.1131,7.8271) (8.3152,8.0034) (8.5171,8.1797) (8.7187,8.3559) (8.9200,8.5322) (9.1212,8.7085) (9.3220,8.8847) (9.5227,9.0610) (9.7231,9.2373) (9.9234,9.4136) (10.1234,9.5898) (10.3232,9.7661) (10.5228,9.9424) (10.7222,10.1186) (10.9214,10.2949) (11.1204,10.4712) (11.3193,10.6475) (11.5180,10.8237) (11.7165,11.0000)};
\draw[thick] plot coordinates {(-2.0000,0.0000) (-2.0068,0.0500) (-2.0237,0.1000) (-2.0455,0.1500) (-2.0681,0.2000) (-2.0888,0.2500) (-2.1063,0.3000) (-2.1198,0.3500) (-2.1292,0.4000) (-2.1345,0.4500) (-2.1359,0.5000) (-2.1337,0.5500) (-2.1282,0.6000) (-2.0872,0.7763) (-2.0210,0.9525) (-1.9377,1.1288) (-1.8427,1.3051) (-1.7392,1.4814) (-1.6294,1.6576) (-1.5147,1.8339) (-1.3960,2.0102) (-1.2741,2.1864) (-1.1495,2.3627) (-1.0226,2.5390) (-0.8937,2.7153) (-0.7630,2.8915) (-0.6307,3.0678) (-0.4971,3.2441) (-0.3622,3.4203) (-0.2261,3.5966) (-0.0890,3.7729) (0.0491,3.9492) (0.1880,4.1254) (0.3278,4.3017) (0.4684,4.4780) (0.6097,4.6542) (0.7517,4.8305) (0.8944,5.0068) (1.0376,5.1831) (1.1814,5.3593) (1.3258,5.5356) (1.4706,5.7119) (1.6160,5.8881) (1.7618,6.0644) (1.9081,6.2407) (2.0548,6.4169) (2.2019,6.5932) (2.3494,6.7695) (2.4973,6.9458) (2.6455,7.1220) (2.7941,7.2983) (2.9430,7.4746) (3.0922,7.6508) (3.2417,7.8271) (3.3916,8.0034) (3.5417,8.1797) (3.6921,8.3559) (3.8428,8.5322) (3.9938,8.7085) (4.1450,8.8847) (4.2964,9.0610) (4.4481,9.2373) (4.6000,9.4136) (4.7521,9.5898) (4.9045,9.7661) (5.0571,9.9424) (5.2099,10.1186) (5.3629,10.2949) (5.5160,10.4712) (5.6694,10.6475) (5.8230,10.8237) (5.9767,11.0000)};
\draw[thick] plot coordinates {(-3.0000,0.0000) (-3.0001,0.0500) (-3.0004,0.1000) (-3.0014,0.1500) (-3.0032,0.2000) (-3.0058,0.2500) (-3.0094,0.3000) (-3.0140,0.3500) (-3.0194,0.4000) (-3.0257,0.4500) (-3.0327,0.5000) (-3.0402,0.5500) (-3.0481,0.6000) (-3.0772,0.7763) (-3.1045,0.9525) (-3.1268,1.1288) (-3.1429,1.3051) (-3.1524,1.4814) (-3.1552,1.6576) (-3.1518,1.8339) (-3.1425,2.0102) (-3.1277,2.1864) (-3.1080,2.3627) (-3.0835,2.5390) (-3.0548,2.7153) (-3.0220,2.8915) (-2.9855,3.0678) (-2.9456,3.2441) (-2.9025,3.4203) (-2.8563,3.5966) (-2.8072,3.7729) (-2.7555,3.9492) (-2.7014,4.1254) (-2.6448,4.3017) (-2.5860,4.4780) (-2.5250,4.6542) (-2.4621,4.8305) (-2.3972,5.0068) (-2.3306,5.1831) (-2.2621,5.3593) (-2.1921,5.5356) (-2.1204,5.7119) (-2.0472,5.8881) (-1.9726,6.0644) (-1.8965,6.2407) (-1.8192,6.4169) (-1.7405,6.5932) (-1.6606,6.7695) (-1.5795,6.9458) (-1.4972,7.1220) (-1.4139,7.2983) (-1.3294,7.4746) (-1.2440,7.6508) (-1.1575,7.8271) (-1.0701,8.0034) (-0.9817,8.1797) (-0.8924,8.3559) (-0.8022,8.5322) (-0.7112,8.7085) (-0.6193,8.8847) (-0.5266,9.0610) (-0.4331,9.2373) (-0.3389,9.4136) (-0.2439,9.5898) (-0.1483,9.7661) (-0.0518,9.9424) (0.0452,10.1186) (0.1430,10.2949) (0.2414,10.4712) (0.3405,10.6475) (0.4401,10.8237) (0.5404,11.0000)};
\end{scope}
\fill (0,0) circle (2.2pt);
\fill (-3,3.0000) circle (2.2pt);
\fill (-2,1.0000) circle (2.2pt);
\draw[fill=white] (-2,6.0000) circle (2.2pt);
\fill (-1,0.2867) circle (2.2pt);
\fill (-1,2.5701) circle (2.2pt);
\draw[fill=white] (-1,8.1433) circle (2.2pt);
\fill (0,1.0767) circle (2.2pt);
\fill (0,3.8867) circle (2.2pt);
\draw[fill=white] (0,10.0367) circle (2.2pt);
\fill (1,0.2136) circle (2.2pt);
\fill (1,1.8543) circle (2.2pt);
\draw[fill=white] (1,5.1368) circle (2.2pt);
\fill (2,0.5287) circle (2.2pt);
\fill (2,2.6539) circle (2.2pt);
\draw[fill=white] (2,6.3512) circle (2.2pt);
\fill (3,0.9121) circle (2.2pt);
\fill (3,3.4716) circle (2.2pt);
\draw[fill=white] (3,7.5420) circle (2.2pt);
\fill (4,1.3463) circle (2.2pt);
\fill (4,4.3036) circle (2.2pt);
\draw[fill=white] (4,8.7158) circle (2.2pt);
\fill (5,1.8202) circle (2.2pt);
\draw[fill=white] (5,5.1471) circle (2.2pt);
\draw[fill=white] (5,9.8765) circle (2.2pt);
\fill (6,2.3264) circle (2.2pt);
\draw[fill=white] (6,6.0000) circle (2.2pt);
\fill (7,2.8596) circle (2.2pt);
\draw[fill=white] (7,6.8609) circle (2.2pt);
\fill (8,3.4157) circle (2.2pt);
\draw[fill=white] (8,7.7286) circle (2.2pt);
\fill (9,3.9917) circle (2.2pt);
\draw[fill=white] (9,8.6023) circle (2.2pt);
\draw[fill=white] (10,4.5850) circle (2.2pt);
\draw[fill=white] (10,9.4811) circle (2.2pt);
\draw (9.6911,4.220000000000001) -- (9.6911,4.58);
\draw (4.1149,4.220000000000001) -- (4.1149,4.58);
\draw (0.4062,4.220000000000001) -- (0.4062,4.58);
\draw (-2.6123,4.220000000000001) -- (-2.6123,4.58);
\node[font=\small] at (8.415,2.950) {$\beta_{1}$};
\node[font=\small] at (8.472,7.250) {$\beta_{2}$};
\node[font=\small] at (5.381,9.250) {$\beta_{3}$};
\node[font=\small] at (0.545,9.550) {$\beta_{4}$};
\node[font=\scriptsize,rotate=64] at (-3.0,8.05) {$\Lambda_3(\beta,z)=0$};
\end{tikzpicture}
\caption{The zero set of $(\beta,z)\mapsto Q_3(\beta,z)$ in
$\R\times(0,\infty)$ consists of the graphs of the functions $z\mapsto\beta_m(z)$, $m=1,...,4$, where the $m$-th graph emanates
from the point $(-(m-1),0)$. In the shaded region $\Lambda_3(\beta,z)<0$ the curves move to the left, in the region $\Lambda_3(\beta,z)>0$ they move
to the right.}
\label{fig:laguerre}
\end{figure}
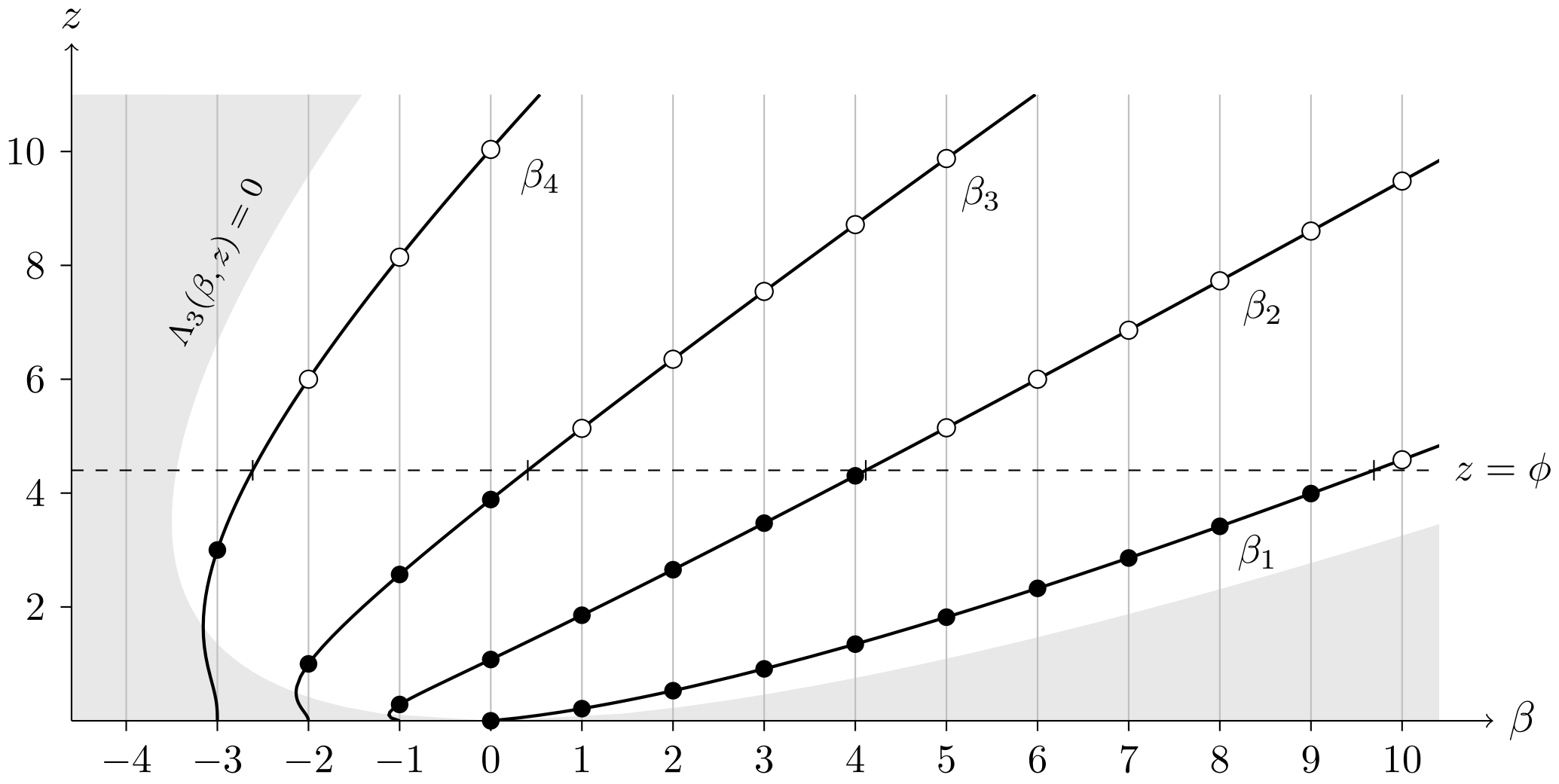

By Proposition~\ref{prop:jacobiQ}\,(ii), the right-hand side of \eqref{eq:slopeQ} has the sign of $\Lambda_j(\beta_m(z),z)$. Hence the curve $z\mapsto(\beta_m(z),z)$ moves to the
right in the allowed region and to the left in the forbidden region, see Figure~\ref{fig:laguerre}.

\subsection{Zeros at integer parameters lie in the allowed region}

The following lemma is the counterpart of Lemma~\ref{lem:allowedB} and the key to the counting argument. 

\begin{lemma}\label{lem:allowedQ}
Let $j\in\N_0$, $\beta\in\Z$ and $t>0$ with $Q_j(\beta,t)=0$. Then $\Lambda_j(\beta,t)>0$.
\end{lemma}

\begin{proof}
Let $y=f_{j,\beta}$. By \eqref{eq:f} and \eqref{eq:fQ}, we have $y'(t)=0$ and
\begin{equation}\label{eq:boundaryQ}
zy'(z)y(z)=\tfrac12 z^{\beta}e^{-z} Q_j(\beta,z) P_j(\beta,z),\qquad z>0 .
\end{equation}
We multiply the differential equation \eqref{eq:fode} by $y$ and integrate by parts. This gives for any $0<s<r$
\begin{equation}\label{eq:energyQ}
\int_s^r z y'(z)^2\,\dd z=ry'(r)y(r)-sy'(s)y(s)+\int_s^r\frac{\Lambda_j(\beta,z)}{4z} y(z)^2\,\dd z .
\end{equation}
Suppose that $\Lambda_j(\beta,t)\le0$. Since $z\mapsto\Lambda_j(\beta,z)$ is concave, we have $\Lambda_j(\beta,z)\le0$ for all
$z\in[t,\infty)$ or $\Lambda_j(\beta,z)\le0$ for all $z\in(0,t]$.

\emph{First case: $\Lambda_j(\beta,z)\le0$ for all $z\in[t,\infty)$.} By \eqref{eq:energyQ} with $s=t$, we have
$\int_t^rz y'(z)^2\,\dd z\le ry'(r)y(r)$ for all $r>t$, and the right-hand side tends to $0$ as $r\to\infty$ by
\eqref{eq:boundaryQ}. Hence $y'=0$ on $[t,\infty)$.

\emph{Second case: $\Lambda_j(\beta,z)\le0$ for all $z\in(0,t]$ and $\Lambda_j(\beta,z)>0$ for some $z\in(t,\infty)$.} Then
$\beta\ge-j$, because for $\beta\le-j-1$ we have $(z-\beta)^2=(z+|\beta|)^2\ge4|\beta|z>(4j+2)z$ for any $z>0$, that is,
$\Lambda_j(\beta,z)<0$ for any $z>0$. We claim that for $\beta \geq -j$ we have
$sy'(s)y(s)\to0$ as $s\searrow0$. By \eqref{eq:boundaryQ}, this is clear if $\beta\ge1$, and it holds for $\beta=0$ since
$Q_j(0,0)=0$ by Lemma~\ref{lem:alg}\,(iii). If $-j\le\beta\le-1$, set $k=-\beta$. Then \eqref{eq:negparam} and Lemma~\ref{lem:alg}\,(iv) show that
$P_j(\beta,z)=O(z^k)$ and $Q_j(\beta,z)=O(z^k)$ as $z\to0$, so that the right-hand side of
\eqref{eq:boundaryQ} is also $O(z^k)$  as $z\to0$. Now \eqref{eq:energyQ} with $r=t$ gives $\int_s^tz\,y'(z)^2\,\dd z\le-sy'(s)y(s)\to0$ as
$s\searrow0$. Hence $y'=0$ on $(0,t]$.

In both cases $y'$ vanishes on an interval, and so does $z\mapsto Q_j(\beta,z)$  by \eqref{eq:fQ}. This is a contradiction, since
$z\mapsto Q_j(\beta,z)$ is a polynomial of degree $j+1$.
\end{proof}

Lemma~\ref{lem:allowedQ} has no counterpart for non-integer $\beta<0$. In this case
$f_{j,\beta}(z)\sim(\beta+1)_jz^{\beta/2}$ is unbounded as $z\searrow0$, the boundary term $sy'(s)y(s)$ in \eqref{eq:energyQ}
does not tend to $0$ as $s\searrow0$, and $z \mapsto Q_j(\beta,z)$ may have zeros in the forbidden region.

We now combine Proposition~\ref{prop:jacobiQ} and Lemma~\ref{lem:allowedQ} with the results of Section~\ref{sec:crossing}.

\begin{proposition}\label{prop:crossQ}
Let $j\in\N_0$, $m\in\{1,...,j+1\}$, and let $\beta_m\colon[0,\infty)\to\R$ be the functions from
Proposition~\ref{prop:jacobiQ}.
\begin{enumerate}[label=\textup{(\roman*)}]
\item If $t>0$ and $\beta_m(t)\in\Z$, then $\beta_m'(t)>0$.
\item $\beta_1(z)\ge z$ for all $z>0$. In particular, $\beta_1(z)>0$ for all $z>0$.
\item If $m\ge2$, then $\beta_m(z)<-(m-1)$ for all sufficiently small $z>0$.
\item $\beta_m(z)>-m$ for all $z>0$.
\item For every $\phi>0$,
\[
\#\bigl\{t\in(0,\phi):\beta_m(t)\in\Z\bigr\}=\bigl\lceil\beta_m(\phi)\bigr\rceil+m-1-\delta_{m1}.
\]
\end{enumerate}
\end{proposition}

\begin{proof}
(i) Let $\beta:=\beta_m(t)\in\Z$. Then $Q_j(\beta,t)=0$, hence $\Lambda_j(\beta,t)>0$ by Lemma~\ref{lem:allowedQ} and
$P_j(\beta,t)\neq0$ by Proposition~\ref{prop:jacobiQ}\,(ii), and the claim follows from \eqref{eq:slopeQ}.

(ii) The largest eigenvalue of $\cS_j(z)$ is $\beta_1(z)$ and hence by the variational principle $\beta_1(z) \geq \langle \cS_j(z)e_0,e_0\rangle=z$.

(iii) Let $m\ge2$. Since $\beta_m(z)\to-(m-1)\le-1$ as $z\searrow0$,
we have $\Lambda_j(\beta_m(z),z)=(4j+2)z-(z-\beta_m(z))^2\to-(m-1)^2<0$ as $z\searrow0$. By \eqref{eq:slopeQ} and
Proposition~\ref{prop:jacobiQ}\,(ii) there is $\varepsilon>0$ such that $\frac{d}{dz}\beta_m(z)<0$ on $(0,\varepsilon)$. As $\beta_m$ is
continuous at $0$, this gives $\beta_m(z)<\beta_m(0)=-(m-1)$ for $z\in(0,\varepsilon)$.

(iv) and (v). By Proposition~\ref{prop:jacobiQ}\,(iii) and by (i), the function $b=\beta_m$ satisfies the assumptions of
Corollary~\ref{cor:crossing} with $b_0=-(m-1)$. By (ii) and (iii), part (i) of the corollary applies if $m=1$ and part (ii) applies if
$m\ge2$. This gives $\beta_m(z)>-m$ for $z>0$ and $m\ge2$ and the formula in (v).
\end{proof}

\subsection{Vieta's formula}

The counterpart of the sum rule of Lemma~\ref{lem:sumrule} for the zeros of $\beta\mapsto Q_j(\beta,z)$ is Vieta's formula. It follows directly from the Jacobi matrix $\cS_j(z)$.

\begin{lemma}\label{lem:vieta}
Let $j\in\N_0$. For every $z>0$,
\begin{equation}\label{eq:vietaQ}
\sum_{m=1}^{j+1} (\beta_m(z)+m-1 )=(j+1)z .
\end{equation}
\end{lemma}

\begin{proof}
By Proposition~\ref{prop:jacobiQ}\,(i), the numbers $\beta_1(z),...,\beta_{j+1}(z)$ are the eigenvalues of $\cS_j(z)$. Hence their sum is the trace of $\cS_j(z)$, which is $\sum_{k=0}^{j}(z-k)=(j+1)z-\sum_{m=1}^{j+1}(m-1)$.
\end{proof}

\section{The magnetic Neumann Laplacian on the disk}\label{sec:magnetic}

Throughout this section, $B>0$ is fixed, $R>0$ and $\phi=BR^2/2$. We first reduce the eigenvalue problem for $\tilde H_B^{D_R}$
to a family of one-dimensional problems. This is standard, see \cite{SaintJames,HelfferLena,CLPS} and, for the Dirichlet problem,
\cite[Section~2.1]{BaurWeidl}. We include the short argument, since the precise form of the reduction is needed below.

\subsection{Separation of variables}

Let
\[
M(a,b,z)=\sum_{k =0}^\infty\frac{(a)_k}{(b)_k k!}z^k
\]
be Kummer's confluent hypergeometric function \cite[\S13.2]{DLMF}. For $b>0$ it is an entire function of $(a,z)$ and
$w=M(a,b,\cdot)$ solves Kummer's equation
$$zw''+(b-z)w'-aw=0.$$ For $l\in\Z$, $\mu\in\R$ and $z>0$ we put
\begin{equation}\label{eq:gl}
R_l(z;\mu):=z^{|l|/2}e^{-z/2} M\bigg(\frac12\bigg(l+|l|+1-\frac{\mu}{B}\bigg),|l|+1,z\bigg) .
\end{equation}
The computation which leads to \eqref{eq:fode}, with $|l|$ in place of $\beta$ and Kummer's equation in place of
\eqref{eq:Pode}, shows that $y=R_l(\cdot\,;\mu)$ satisfies
\begin{equation}\label{eq:radial}
-(zy')'+\frac{(z+l)^2}{4z} y=\frac{\mu}{2B} y
\end{equation}
on $(0,\infty)$. Here and below, $\partial_zR_l(\phi;\mu)$ denotes the derivative of $R_l(z;\mu)$ with respect to $z$, evaluated at
$z=\phi$.

\begin{lemma}\label{lem:separation}
Let $l\in\Z$.
\begin{enumerate}[label=\textup{(\roman*)}]
\item Let $\mu\in\R$. The number $\mu$ is an eigenvalue of $\tilde H_B^{D_R}$ with an eigenfunction of the form
$u(x)=Z(r)e^{il\theta}$ in polar coordinates $x=(r\cos\theta,r\sin\theta)$ if and only if $\partial_zR_l(\phi;\mu)=0$. In this case
$Z$ is a multiple of $r\mapsto R_l(Br^2/2;\mu)$.
\item The zeros of $\mu\mapsto\partial_zR_l(\phi;\mu)$ form an increasing sequence $0<\mu_{1,l}(\phi)<\mu_{2,l}(\phi)<...$ which
tends to $+\infty$. The numbers $\mu_{m,l}(\phi)$, $m\in\N$, $l\in\Z$, are precisely the eigenvalues of $\tilde H_B^{D_R}$, repeated
according to multiplicity. Consequently,
\begin{equation}\label{eq:Nbranches}
N_<(\mu,\tilde H_B^{D_R})=\#\{(m,l)\in\N\times\Z:\mu_{m,l}(\phi)<\mu \},\qquad\mu\in\R .
\end{equation}
\item If $l\ge1$, then $\mu_{m,l}(\phi)>2lB$ for all $m\in\N$.
\end{enumerate}
\end{lemma}

\begin{proof}
The quadratic form of the magnetic Laplacian and its domain $H^1(D_R)$ are invariant under rotations about the origin. Hence $\tilde H_B^{D_R}$ commutes with
these rotations and is reduced by the decomposition 
$$L^2(D_R)=\bigoplus_{l\in \Z} \HH_l, \qquad \HH_l =\{u \in L^2(D_R) \, : \,  u(x)=Z(r)e^{il\theta} \}.$$
Consequently, the eigenvalues of $\tilde H_B^{D_R}$, counted with multiplicity, are obtained by
collecting the eigenvalues of its parts in the subspaces $\HH_l$.

For $u(x)=Z(r)e^{il\theta} \in \HH_l \cap H^1(D_R)$, $l\in\Z$, we have
\begin{align}
\begin{split} \label{eq:formz}
     \int_{D_R}  |(-i\nabla+A)u|^2 \, \dd x&= 2\pi \int_0^R  \bigg( |Z'|^2+\bigg(\frac lr+\frac{Br}{2}\bigg)^2|Z|^2 \bigg) \, r \, \dd r\\
    &=4\pi \int_0^\phi\bigg(z|y'|^2+\frac{(z+l)^2}{4z}\,|y|^2\bigg)\dd z   
\end{split}
\end{align}
where we used the substitution $z=Br^2/2$ and $y(z)=Z(r)$ in the second step. Furthermore,
\begin{align} \label{eq:L2normz}
    \int_{D_R}  |u|^2 \, \dd x&=\frac{2\pi}{B}\int_0^\phi|y|^2\,\dd z. 
\end{align}

(i) ``$\Rightarrow$'': Let $u\in H^1(D_R)$ with $u(x)=Z(r)e^{il\theta}$ be an eigenfunction of the magnetic Neumann Laplacian $\tilde H_B^{D_R}$
with eigenvalue $\mu\in \R$, and let $y(z)=Z(r)$. We test the weak form of the eigenvalue equation with
$w(x)=\varphi(B|x|^2/2)\,e^{il\theta}$, where $\varphi\in C^\infty([0,\phi])$ vanishes near $0$. By \eqref{eq:formz},
\eqref{eq:L2normz} and polarization, $y$ satisfies
\begin{align} \label{eq:weak-ev-eq}
\int_0^\phi\bigg(zy' \overline{\varphi'}+\frac{(z+l)^2}{4z} y \overline\varphi\bigg)\, \dd z=\frac{\mu}{2B}\int_0^\phi y \overline\varphi\,\dd z
\end{align}
for all such $\varphi$. Since $y\in H^1((\varepsilon,\phi))$ for every $\varepsilon\in(0,\phi)$, $y$ is continuous on $(0,\phi]$. Choosing $\varphi\in C_c^\infty((0,\phi))$ shows that $zy'$ has the weak derivative
$\bigl(\frac{(z+l)^2}{4z}-\frac{\mu}{2B}\bigr)y$ on $(0,\phi)$, which is continuous on $(0,\phi]$. Since a function on an interval
whose weak derivative is continuous coincides a.e.\ with a $C^1$-function \cite[Theorem~8.2]{Brezis}, first $zy'$ and then $y$ are
$C^1$ on $(0,\phi]$, and $y$ satisfies \eqref{eq:radial} pointwise. By bootstrapping, $y$ is a $C^\infty$-solution of
\eqref{eq:radial} on $(0,\phi]$. An integration by parts in \eqref{eq:weak-ev-eq} with $\varphi(\phi)\neq 0$ shows that $y'(\phi)=0$.
Moreover, $y$ is bounded near $0$. Indeed, since $\operatorname{div}A=0$, testing the weak eigenvalue equation with
$w\in C_c^\infty(D_R)$ shows that $u$ is a weak solution of $-\Delta u=\mu u+2iA\cdot\nabla u-|A|^2u$ in $D_R$. The right-hand side
lies in $L^2(D_R)$. Hence, by interior elliptic regularity \cite[Theorem~8.8]{GilbargTrudinger} applied to the real and the imaginary part of $u$, we have $u\in H^2_{\mathrm{loc}}(D_R)$. By the Sobolev embedding theorem, $u$ is continuous in $D_R$ and hence bounded near $0$.

Let $\tilde y:=R_l(\cdot\,;\mu)$. Since $M(a,b,0)=1$, we have $\tilde y(z)=z^{|l|/2}(1+O(z))$ as $z\searrow0$. By Abel's identity, if $y$ were not a multiple of
$\tilde y$, the Wronskian $W:=z(\tilde yy'-\tilde y'y)$ of the two solutions $y$ and $\tilde y$ of \eqref{eq:radial} would be a non-zero constant, and
integrating $(y/\tilde y)'=W/(z\tilde y^2)$ near $0$ would give $|y(z)|=\frac{|W|}{|l|}\,z^{-|l|/2}(1+o(1))$ if $l\neq0$ and
$|y(z)|=|W|\,|\log z|\,(1+o(1))$ if $l=0$ as $z\searrow0$. This contradicts the boundedness of $y$. Hence $y$ is a multiple of $\tilde y$ and $y'(\phi)=0$ means $\partial_zR_l(\phi;\mu)=0$.

``$\Leftarrow$'': Let $\mu\in \R$ such that $\partial_zR_l(\phi;\mu)=0$ and $u(x)=R_l(Br^2/2;\mu)\,e^{il\theta}$. By definition, $u$ is smooth on $\overline{D_R}$, it satisfies $(-i\nabla+A)^2u=\mu u$ in $D_R$ and $\partial_ru=0$ on $\partial D_R$. Hence, $u$ is an eigenfunction with
eigenvalue $\mu$.

(ii) By (i), the eigenvalues of the part of $\tilde H_B^{D_R}$ in $\HH_l$ are the zeros of $\mu\mapsto\partial_zR_l(\phi;\mu)$, and
each of them is simple (in $\HH_l$). They are positive, since the quadratic form of the magnetic Laplacian is positive for $y\neq0$ by \eqref{eq:formz}, and they accumulate only at $+\infty$, since $\tilde H_B^{D_R}$ has compact resolvent and $\HH_l$ is infinite-dimensional.

(iii) Suppose $l\geq 1$ and let $u(x)=R_l(Br^2/2;\mu_{m,l}(\phi)) e^{il\theta}$ be an eigenfunction of $\tilde H_B^{D_R}$ with
eigenvalue $\mu_{m,l}(\phi)$. Then $y=R_l(\, \cdot \,;\mu_{m,l}(\phi))$ with $y'(\phi)=0$ and by \eqref{eq:formz} and \eqref{eq:L2normz},
\begin{align*}
    \mu_{m,l}(\phi)= \frac{\int_{D_R}  |(-i\nabla+A)u|^2 \, \dd x}{\int_{D_R}  |u|^2 \, \dd x} = 2B \frac{\int_0^\phi (z|y'|^2+\frac{(z+l)^2}{4z}\,|y|^2)\dd z}{\int_0^\phi|y|^2\,\dd z} .
\end{align*}
Since $\frac{(z+l)^2}{4z}-l=\frac{(z-l)^2}{4z}>0$ for $z\neq l$, the numerator is larger than $l\int_0^\phi|y|^2\,\dd z$ and therefore $\mu_{m,l}(\phi)>2lB$.
\end{proof}

Since $B$ is fixed and every $\phi>0$ is the flux through the disk of radius $R=(2\phi/B)^{1/2}$, Lemma~\ref{lem:separation}\,(ii)
defines functions $\mu_{m,l}\colon(0,\infty)\to(0,\infty)$, which we call the eigenvalue branches. The quotients $\mu_{m,l}(\phi)/B$
are the Neumann counterparts of the functions $B\mapsto\lambda_{m,l}(B)/B$ of \cite[Section~3]{Baur}, expressed in terms of the
flux.

The Neumann eigenvalue branches do not share the monotonicity properties of the Dirichlet branches. While $\mu_{1,0}$ is indeed strictly increasing, every other branch tends to $+\infty$ as $\phi\searrow0$ by the lemma below. Hence, $\mu_{m,l}/B$ is in general not monotone.

\begin{lemma}\label{lem:smallflux}
The eigenvalue branches have the following properties.
\begin{enumerate}[label=\textup{(\roman*)}]
\item $\mu_{1,0}(\phi)<B$ for all $\phi>0$.
\item For every $j\in\N_0$ there is $\phi_j>0$ such that 
$$\mu_{m,l}(\phi)>(2j+1)B$$ 
for all $\phi\in(0,\phi_j)$ and all $(m,l)\in\N\times\Z$ with $(m,l)\neq(1,0)$.
\end{enumerate}
\end{lemma}

\begin{proof}
(i) To prove the upper bound, it suffices to choose the radial function $u(x)=e^{-B|x|^2/4}$ as a test function, that is, $y(z)=e^{-z/2}$. Since $z|y'|^2+\frac{z}{4} |y|^2=\frac z2e^{-z}$, we obtain by \eqref{eq:formz} and \eqref{eq:L2normz}
\[
\frac{\mu_{1,0}(\phi)}{B}\le\frac{\int_{D_R} |(-i\nabla +A)u|^2 \, \dd x}{B\int_{D_R} |u|^2 \, \dd x} =\frac{2\int_0^\phi (z|y'|^2+\frac{z}{4} |y|^2)\,\dd z}{\int_0^\phi|y|^2\,\dd z}=\frac{\int_0^\phi ze^{-z}\,\dd z}{\int_0^\phi e^{-z}\,\dd z}
=1-\frac{\phi}{e^{\phi}-1}<1 .
\]

(ii) For $u\in H^1(D_R)$ we have $|(-i\nabla+A)u|^2\ge\frac12|\nabla u|^2-|A|^2|u|^2$ pointwise and $|A|\le\frac{BR}{2}$ on $D_R$. By the variational principle, 
$$\mu_2(D_R,B)\ge\frac12\mu_2(D_R)-\frac{B^2R^2}{4}.$$
Since $\mu_2(D_R)=(j_{1,1}')^2/R^2$ where $j_{1,1}'$ is the first positive zero of $J_1'$, this implies
\[
\frac{\mu_2(D_R,B)}{B}\ge\frac{(j_{1,1}')^2}{4\phi}-\frac\phi2 ,
\]
and hence there exists $\phi_j>0$ such that the right-hand side exceeds $(2j+1)$ if $\phi \in (0,\phi_j)$. For such $\phi$, at most one eigenvalue of $\tilde H_B^{D_R}$ does not exceed $(2j+1)B$. By (i), $\mu_{1,0}(\phi)$ is such an eigenvalue, and the claim follows from
Lemma~\ref{lem:separation}\,(ii).
\end{proof}

The next lemma says that at the Landau levels, the radial solutions \eqref{eq:gl} are up to a constant factor the same as the functions $f_{j,\beta}$ from \eqref{eq:f}. This is the place that connects the Neumann eigenvalue branches $\mu_{m,l}(\phi)$ to the zeros of $Q_j(\beta,z)$.

\begin{lemma}\label{lem:landaulevel}
Let $j\in\N_0$ and $l\in\Z$ with $l\le j$. Then there is a constant $c_{j,l}\neq0$ such that
\[
R_l(z;(2j+1)B)=c_{j,l} f_{j,-l}(z),\qquad z>0 .
\]
Consequently, for $t>0$ we have $\partial_zR_l(t;(2j+1)B)=0$ if and only if $Q_j(-l,t)=0$.
\end{lemma}

\begin{proof}
For $\mu=(2j+1)B$ the first argument of $M$ in \eqref{eq:gl} is $-k$ with $k:=j-\max\{l,0\}\in\N_0$. Comparing the power series of
$M$ with \eqref{eq:Pj}, one finds $(|l|+1)_k \, M(-k,|l|+1,z)=P_k(|l|,z)$, compare \cite[Section~3]{Baur}. Hence
\[
R_l(z;(2j+1)B)=\frac{1}{(|l|+1)_k}\,z^{|l|/2}e^{-z/2}P_k(|l|,z) .
\]
If $l\le0$, then $k=j$ and $|l|=-l$, and the right-hand side is $f_{j,-l}(z)/(|l|+1)_j$. If $1\le l\le j$, then $k=j-l$, and
\eqref{eq:negparam} gives
\[
f_{j,-l}(z)=z^{-l/2}e^{-z/2} P_{j}(-l,z)=z^{-l/2}e^{-z/2} (-z)^l P_{j-l}(l,z)=(-1)^l z^{|l|/2}e^{-z/2} P_{k}(|l|,z),
\]
so that $R_l(z;(2j+1)B)=(-1)^lf_{j,-l}(z)/(l+1)_{j-l}$. The last assertion follows from \eqref{eq:fQ}.
\end{proof}

\subsection{Variation of the flux}\label{sec:flux}

In this subsection we vary $\phi$, that is, the radius $R=(2\phi/B)^{1/2}$, while $B$ remains fixed. In the Dirichlet case, the
functions $B\mapsto\lambda_{m,l}(B)/B$ are strictly decreasing \cite[Section~3]{BaurWeidl}, and this was used in
\cite[Lemma~3.1]{Baur} to decide on which side of a Landau level an eigenvalue lies. Since $\lambda_{m,l}(B)/B$ depends only on the
flux by scaling, this means that for fixed $B$ the Dirichlet eigenvalue branches are strictly decreasing functions of $\phi$. The
Neumann eigenvalue branches $\mu_{m,l}$ do not share this monotonicity property. As a substitute, we compute their derivatives.

\begin{lemma}\label{lem:hadamard}
Let $l\in\Z$ and $m\in\N$. The eigenvalue branch $\mu_{m,l}$ is real-analytic on $(0,\infty)$, and for every $\phi>0$,
\begin{equation}\label{eq:hadamard}
\mu_{m,l}'(\phi)=-\bigg(\mu-B\,\frac{(\phi+l)^2}{2\phi}\bigg)\frac{R_l(\phi;\mu)^2}{\int_0^{\phi}R_l(z;\mu)^2\,\dd z}\Bigg|_{\mu=\mu_{m,l}(\phi)} .
\end{equation}
Moreover, $R_l(\phi;\mu_{m,l}(\phi))\neq0$.
\end{lemma}

\begin{proof}
We first remark that $\mu_{m,l}(\phi)$ is continuous with respect to $\phi$. Indeed, by Lemma~\ref{lem:separation}\,(ii) and the min-max principle, $\mu_{m,l}(\phi)$ is the $m$-th min-max value of the quotient of \eqref{eq:formz} and \eqref{eq:L2normz}. Substituting $z=\phi s$, $s\in(0,1)$, the $\phi$-dependence in both integrals becomes part of the integrand and it is immediate that $\mu_{m,l}$ is continuous on $(0,\infty)$.

Now let $\mu\in\R$ and write $y=R_l(\cdot\,;\mu)$ and $\dot y=\partial_\mu R_l(\cdot\,;\mu)$. Differentiating
\eqref{eq:radial} with respect to $\mu$, we obtain
$-(z\dot y')'+\frac{(z+l)^2}{4z} \dot y=\frac{\mu}{2B}\dot y+\frac{1}{2B} y$. Together with \eqref{eq:radial} this gives
\begin{align} \label{eq:Wronskian_ddz}
    \frac{\dd}{\dd z}\Bigl(z (y \dot y'-y' \dot y)\Bigr)=y (z\dot y')'-(zy')' \dot y=-\frac{1}{2B} y^2 .
\end{align}
By \eqref{eq:gl}, $y(z;\mu)=z^{|l|/2}h(z,\mu)$ with a function $h$ which is entire in both variables, and a direct computation gives
$z (y \dot y'-y' \dot y)=z^{|l|+1}(h\,\partial_\mu\partial_zh-\partial_zh\,\partial_\mu h)$, which tends to $0$ as $z\searrow0$.
Integrating \eqref{eq:Wronskian_ddz} from $0$ to $\phi$ yields
\begin{equation}\label{eq:wronski_e}
\phi \cdot (R_l\,\partial_\mu\partial_zR_l-\partial_zR_l\,\partial_\mu R_l )(\phi;\mu)=-\frac{1}{2B}\int_0^\phi R_l(z;\mu)^2\,\dd z
\qquad\text{for all }\phi>0 .
\end{equation}

We now use this identity to prove the lemma. Let $\phi_0>0$ and $\mu_0:=\mu_{m,l}(\phi_0)$, so that $\partial_zR_l(\phi_0;\mu_0)=0$. Then \eqref{eq:wronski_e} with $(\phi,\mu)=(\phi_0,\mu_0)$ gives
\begin{align*}
    \phi_0\,R_l(\phi_0;\mu_0)\,\partial_\mu\partial_zR_l(\phi_0;\mu_0)= -\frac{1}{2B}\int_0^{\phi_0} R_l(z;\mu_0)^2\,\dd z <0 .
\end{align*}
Hence $R_l(\phi_0;\mu_0)\neq0$ and
\begin{align} \label{eq:muz_derivR}
    \partial_\mu\partial_zR_l(\phi_0;\mu_0)=-\frac{\int_0^{\phi_0}R_l(z;\mu_0)^2\,\dd z}{2B\phi_0 R_l(\phi_0;\mu_0)}\neq0 .
\end{align}
The function $(\phi,\mu)\mapsto\partial_zR_l(\phi;\mu)$ is real-analytic on $(0,\infty)\times\R$ by \eqref{eq:gl}, since
$M(a,|l|+1,z)$ is an entire function of $(a,z)$. By the implicit function theorem, the zero set near $(\phi_0,\mu_0)$ is the graph of
a real-analytic function of $\phi$. This function must coincide with $\mu_{m,l}$ near $\phi_0$, since $\mu_{m,l}$ is continuous and
$\partial_zR_l(\phi;\mu_{m,l}(\phi))=0$ for all $\phi>0$. Hence $\mu_{m,l}$ is real-analytic near $\phi_0$ with
\begin{align} \label{eq:muprime}
\mu_{m,l}'(\phi_0)=- \frac{\partial_z^2R_l(\phi_0;\mu_0)}{\partial_\mu\partial_zR_l(\phi_0;\mu_0)}.    
\end{align}
Since $\partial_zR_l(\phi_0;\mu_0)=0$, equation \eqref{eq:radial} gives
\begin{align} \label{eq:zz_derivR}
    \phi_0\,\partial_z^2R_l(\phi_0;\mu_0)=\bigg(\frac{(\phi_0+l)^2}{4\phi_0}-\frac{\mu_0}{2B}\bigg)R_l(\phi_0;\mu_0).
\end{align}
Combining \eqref{eq:muprime} with \eqref{eq:muz_derivR} and \eqref{eq:zz_derivR}, we obtain \eqref{eq:hadamard}.
\end{proof}

We can now count the eigenvalues with a fixed angular momentum below a Landau level. This replaces \cite[Lemma~3.1]{Baur}.

\begin{proposition}\label{prop:sector}
Let $j\in\N_0$, $l\in\Z$ with $l\le j$, and $\phi>0$. Then
\begin{equation}\label{eq:sector}
\#\{m\in\N:\mu_{m,l}(\phi)<(2j+1)B\}=\delta_{l0}+\#\{t\in(0,\phi):Q_j(-l,t)=0\}.
\end{equation}
\end{proposition}

\begin{proof}
Let $m\in\N$ and $t>0$ with $\mu_{m,l}(t)=(2j+1)B$. By \eqref{eq:Lambda}, we have
$(2j+1)B-B \frac{(t+l)^2}{2t}=\frac{B}{2t} \Lambda_j(-l,t)$. Hence Lemma~\ref{lem:landaulevel} and Lemma~\ref{lem:hadamard} give
\[
\mu_{m,l}'(t)=-\frac{B \Lambda_j(-l,t)}{2t} \frac{f_{j,-l}(t)^2}{\int_0^{t}f_{j,-l}(z)^2\,\dd z}<0 ,
\]
where we used that $f_{j,-l}(t)\neq0$ by Lemma~\ref{lem:hadamard} and that $\Lambda_j(-l,t)>0$ by Lemma~\ref{lem:allowedQ}. Thus
the function $\mu_{m,l}-(2j+1)B$ changes its sign from $+$ to $-$ at each of its zeros. Hence $\mu_{m,l}-(2j+1)B$ has at most one zero in $(0,\infty)$ or in other words, $\mu_{m,l}$ crosses $(2j+1)B$ at most once. Indeed, suppose $\mu_{m,l}-(2j+1)B$ would have at least two zeros. Then between two consecutive zeros $\mu_{m,l}-(2j+1)B$ would be negative just to the right of the first and positive just to the left of the second zero, and
would therefore have another zero between them by continuity, which is a contradiction. 

If $(m,l)=(1,0)$, then $\mu_{1,0}-(2j+1)B$ is negative on $(0,\infty)$ for any $j\in\N_0$ by
Lemma~\ref{lem:smallflux}\,(i), so $\mu_{1,0}$ never crosses $(2j+1)B$. If $(m,l)\neq(1,0)$, then $\mu_{m,l}-(2j+1)B$ is positive near $0$ by Lemma~\ref{lem:smallflux}\,(ii), and therefore
$\mu_{m,l}(\phi)<(2j+1)B$ holds if and only if $\mu_{m,l}-(2j+1)B$ has a zero $t_m\in(0,\phi)$. Consequently, the left-hand side of \eqref{eq:sector} equals $\delta_{l0}+\#\{m\in\N: \exists t_m\in (0,\phi):\mu_{m,l}(t_m)=(2j+1)B\}$. By Lemma~\ref{lem:landaulevel} and Lemma~\ref{lem:separation}\,(ii), a number $t>0$ satisfies  $\mu_{m,l}(t)=(2j+1)B$ for some unique $m\in\N$ if and only if $Q_j(-l,t)=0$. Therefore $m\mapsto t_m$ is a bijection from the set of all $m$ for which $t_m$ exists onto $\{t>0:Q_j(-l,t)=0\}$. Adding the restriction $t<\phi$ proves \eqref{eq:sector}.
\end{proof}

\section{The Neumann count at the Landau levels}\label{sec:Neumann_landau_count}

\begin{proof}[Proof of Theorem~\ref{thm:landauN}]
Let $j\in\N_0$. By Lemma~\ref{lem:separation}\,(ii), (iii) and Proposition \ref{prop:sector},
\begin{align*}
N_<((2j+1)B,\tilde H_B^{D_R})&=\sum_{l\in\Z,\ l\le j}\#\{m\in\N:\mu_{m,l}(\phi)<(2j+1)B\}\\
&=1+\sum_{\beta\in\Z,\ \beta\ge-j}\#\{t\in(0,\phi):Q_j(\beta,t)=0\},
\end{align*}
where we set $\beta=-l$. By Proposition~\ref{prop:jacobiQ}\,(i), for $t>0$ and $\beta\in\Z$ we have $Q_j(\beta,t)=0$ if and
only if $\beta_m(t)=\beta$ for some $m\in\{1,...,j+1\}$, and this $m$ is unique. Moreover, $\beta_m(t)>-m\ge-(j+1)$ by
Proposition~\ref{prop:crossQ}\,(iv), so the restriction $\beta\ge-j$ is automatically satisfied. Interchanging the order of
counting and applying Proposition~\ref{prop:crossQ}\,(v), we obtain
\[
N_<((2j+1)B,\tilde H_B^{D_R})=1+\sum_{m=1}^{j+1}\#\{t\in(0,\phi):\beta_m(t)\in\Z\}
=\sum_{m=1}^{j+1}\Bigl(\bigl\lceil\beta_m(\phi)\bigr\rceil+m-1\Bigr).
\]
This is the first identity in \eqref{eq:landauN}. The second one follows from \eqref{eq:ceil} and Vieta's formula
\eqref{eq:vietaQ}. The inequalities \eqref{eq:twosidedN} together with the characterization of equality follow from $0\le\{t\}<1$.
\end{proof}

\begin{proof}[Proof of Corollary~\ref{cor:fluxN}]
(i) Since $\mu_{n+1}(D_R,B)\ge(2k-1)B$, at most $n$ eigenvalues are smaller than $(2k-1)B$, and \eqref{eq:twosidedN} with
$j=k-1$ gives $k\phi\le N_<((2k-1)B,\tilde{H}_B^{D_R}) \le n$. Hence $B=2\phi/R^2\le\frac{2n}{kR^2}$ and, since $|D_R|=\pi R^2$,
\[
\mu_{n+1}(D_R,B)<(2k+1)B\le\Bigl(1+\frac{1}{2k}\Bigr)\frac{4n}{R^2}=\Bigl(1+\frac{1}{2k}\Bigr)\frac{4\pi n}{|D_R|}.
\]

(ii) Let $n\in\N$ and $j:=\lfloor n/\phi\rfloor\in\N_0$. Then $(j+1)\phi>n$, so \eqref{eq:twosidedN} shows that
$N_<((2j+1)B,\tilde H_B^{D_R})\geq (j+1)\phi>n$. Hence at least $n+1$ eigenvalues are smaller than $(2j+1)B$, that is,
$\mu_{n+1}(D_R,B)<(2j+1)B$. Finally, $(2j+1)B\le\bigl(\frac{2n}{\phi}+1\bigr)B=\frac{4n}{R^2}+B=\frac{4\pi n}{|D_R|}+B$.

(iii) Let $\mu>0$ and $k_0:=\#\{k\in\N:(2k-1)B\le\mu\}$. If $k_0=0$ there is nothing to prove. Otherwise $(2k_0-1)B\le\mu$, and
\eqref{eq:twosidedN} with $j=k_0-1$ gives $N_<(\mu,\tilde H_B^{D_R})\ge N_<((2k_0-1)B,\tilde H_B^{D_R})\ge k_0\phi$.
\end{proof}

\section{Further implications}\label{sec:extensions}

\subsection{Aharonov-Bohm field}\label{sec:ab}

In \cite[Section~7.1]{Baur}, the eigenvalues of the magnetic Dirichlet Laplacian on $D_R$ with an Aharonov-Bohm field were counted
in terms of the zeros of $\nu\mapsto J_\nu(x)$. Here we derive the Neumann counterpart of this formula.

Fix $\phi\in \mathbb{R}$. Let $\tilde H_{AB}^{D_R}=(-i\nabla+\phi A)^2$ with $A(x)=(-x_2,x_1)/|x|^2$ be the magnetic Neumann Laplacian on $D_R$ with Aharonov-Bohm field of flux $\phi$ centred at the origin, $\mu_n^{AB}(D_R)$ its eigenvalues and let
\begin{align*}
        N_<(\mu, \tilde H_{AB}^{D_R}) &= \#\{n\in\N: \mu_n^{AB}(D_R) < \mu \}
    \end{align*} 
be its counting function. The eigenvalues of $\tilde H_{AB}^{D_R}$ are given by $t^2/R^2$, where $t$ runs through the positive zeros of $J_{|l-\phi|}'$, $l\in\Z$, and in addition the number $0$ if $\phi\in\Z$,
see also \cite{CPS,FLPS2}. Then the following counting formula holds.

\begin{theorem}\label{thm:abN}
Let $R>0$, $\mu>0$ and $\phi\in\R$. Then
\begin{equation}\label{eq:abN}
N_<(\mu,\tilde H_{AB}^{D_R})=\sum_{m:\,\nu_m'(R\sqrt\mu)>0}\Bigl(\bigl\lceil\nu_m'(R\sqrt\mu)+\phi\bigr\rceil
+\bigl\lceil\nu_m'(R\sqrt\mu)-\phi\bigr\rceil-1\Bigr).
\end{equation}
\end{theorem}

\begin{proof}
Let $x=R\sqrt\mu$. We first show that for every $c\ge0$
\begin{equation}\label{eq:zerosAB}
\#\{t\in(0,x):J_c'(t)=0\}=\#\{m\in\N:\nu_m'(x)>c\}-\delta_{c0}.
\end{equation}
Let $c\geq 0$. By Proposition~\ref{prop:jacobiB}\,(i), we have
$J_c'(t)=0$ for some $t>0$ if and only if $\nu_m'(t)=c$ for some $m\in\N$, and this $m$ is unique. If $t>0$ and $\nu_m'(t)=c$, then, by repeating the proof of Lemma~\ref{lem:allowedB} with $c$ in place of $|l|$, we have $t>c$. Furthermore, $J_c(t)\neq0$ by Proposition~\ref{prop:jacobiB}\,(ii), so that
$\frac{d}{dx}\nu_m'(t)>0$ by \eqref{eq:slopeB}. Thus Lemma~\ref{lem:crossing} applies to $b=\nu_m'$ and $k=c$. By
Lemma~\ref{lem:crossing}\,(i), each function $\nu_m'$ attains the value $c$ at most once in $(0,\infty)$. Hence 
\begin{equation} 
\#\{t\in(0,x):J_c'(t)=0\}=\#\{m\in\N:\exists  t\in(0,x) : \nu_m'(t)=c \}.
\end{equation}
If $m\ge2$ or $m=1$
and $c>0$, then $\nu_m'(t)<c$ for all sufficiently small $t>0$, since $\nu_m'$ is continuous with $\nu_m'(0)=-(m-1)$, and by
Lemma~\ref{lem:crossing}\,(iii) the value $c$ is attained by $\nu_m'$ in $(0,x)$ if and only if $\nu_m'(x)>c$. If $m=1$ and $c=0$, then the
value $c$ is not attained by $\nu_m'$, although $\nu_1'(x)>c$, since $\nu_1'(t)>0$ for all $t>0$ by Proposition~\ref{prop:crossB}\,(ii). This
proves \eqref{eq:zerosAB}.

The order $|l-\phi|$ vanishes for some $l\in\Z$ if and only if $\phi\in\Z$, and then for exactly one $l$. Hence the eigenvalue
$0$, which is present if and only if $\phi\in\Z$, contributes $\sum_{l\in\Z}\delta_{|l-\phi|,0}$ to the counting function. Thus, by \eqref{eq:zerosAB} with $c=|l-\phi|$ and by interchange of the order of counting,
\begin{align*}
N_<(\mu,\tilde H_{AB}^{D_R})&=\sum_{l\in\Z}\Bigl(\delta_{|l-\phi|,0}+\#\{t\in(0,x):J_{|l-\phi|}'(t)=0\}\Bigr)\\
&=\sum_{l\in\Z}\#\{m\in\N:|l-\phi|<\nu_m'(x)\}\\
&=\sum_{m=1}^{\infty}\#\{l\in\Z:|l-\phi|<\nu_m'(x)\}\\
&=\sum_{m:\,\nu_m'(x)>0}\Bigl(\bigl\lceil\nu_m'(x)+\phi\bigr\rceil+\bigl\lceil\nu_m'(x)-\phi\bigr\rceil-1\Bigr).
\end{align*}
Here all sums are finite, since $\nu_m'(x)\le x-(m-1)\le0$ for $m\ge x+1$ by Proposition~\ref{prop:jacobiB}\,(iii). In the last
step we used that for $\nu>0$ the integers $l$ with $\phi-\nu<l<\phi+\nu$ are $\lfloor\phi-\nu\rfloor+1,...,\lceil\phi+\nu\rceil-1$,
and that $-\lfloor\phi-\nu\rfloor=\lceil\nu-\phi\rceil$.
\end{proof}

\subsection{Neumann balls in higher dimensions}\label{sec:balls}

Another implication of the exact Weyl identity in \cite{Baur} was a counting formula for the Dirichlet Laplacian $-\Delta^D_{B_R^d}$ on the ball $B_R^d=\{x\in\R^d:|x|<R\}$, $d\ge2$. Here, we show a similar counting formula holds for the Neumann Laplacian $-\Delta^N_{B_R^d}$ as well. Let
\[
\kappa_{d,l}:=\binom{l+d-1}{d-1}-\binom{l+d-3}{d-1},\qquad l\in\N_0,
\]
and
\[
A_d(L):=\sum_{l=0}^{L}\kappa_{d,l}=\binom{L+d-1}{d-1}+\binom{L+d-2}{d-1},\qquad L\in\N_0,
\]
where $\binom nk=0$ for $n<k$, so that $\kappa_{d,l}$ is the dimension of the space of spherical harmonics of degree $l$ in $\R^d$.
By separation of variables, a complete system of eigenfunctions of $-\Delta^N_{B_R^d}$ is given by the constant function and the functions
$r^{-(d-2)/2}J_{l+(d-2)/2}(tr/R)\,Y(\omega)$ in polar coordinates $x=r\omega$, where $l\in\N_0$, $Y$ is a spherical harmonic of
degree $l$, and $t>0$ is a zero of the function $t\mapsto tJ_{l+(d-2)/2}'(t)-\frac{d-2}{2}J_{l+(d-2)/2}(t)$. The corresponding eigenvalues
are $0$ and $t^2/R^2$, the latter with multiplicity $\kappa_{d,l}$ for each such pair $(l,t)$.

\begin{theorem}\label{thm:ballsN}
Let $d\ge2$. For every $x>0$ the zeros of the function $\nu\mapsto xJ_\nu'(x)-\frac{d-2}{2}J_\nu(x)$,
$\nu\in\C$, are real and simple, and they form a decreasing sequence $\tilde\nu_1(x)>\tilde\nu_2(x)>...$ . Moreover, for $R>0$ and $\mu>0$,
\begin{equation}\label{eq:ballsN}
N_<(\mu, -\Delta_{B_R^d}^N)=\sum_{m: \,\tilde\nu_m(R\sqrt{\mu}) >\frac{d-2}{2}}A_d\Bigl(\bigl\lceil\tilde\nu_m(R\sqrt\mu)- \tfrac{d-2}{2}\bigr\rceil -1\Bigr).
\end{equation}
\end{theorem}

The proof of Theorem~\ref{thm:ballsN} is parallel to the proof of Theorem~\ref{thm:weylN}. We first give the counterparts of
Proposition~\ref{prop:jacobiB} and Lemma~\ref{lem:allowedB}. Let $d\ge2$. For $x>0$ and $\nu\in\C$ we put
\[
\Phi(\nu,x):=xJ_\nu'(x)-\frac{d-2}{2}J_\nu(x) ,
\]
and for $x\ge0$ we consider on $\ell^2(\N_0)$ the operator
\[
S_{x,d}:=S_x+\frac{d-2}{2}\langle\,\cdot\,,e_0\rangle\,e_0 ,
\]
which is the Jacobi operator \eqref{eq:Sx} with the diagonal entry $0$ at the index $0$ replaced by $\frac{d-2}{2}$. The operator $S_{x,d}$ is self-adjoint on the domain of $S_x$, bounded from above, and has compact
resolvent. We have $S_{x,d}=S_{0,d}+xK$ with $S_{0,d}=\mathrm{diag}(\frac{d-2}{2},-1,-2,...)$ and the operator $K$ from
Section~\ref{sec:jacobiB}. Furthermore, if $x>0$ and $S_{x,d}u=\mu u$ with $u\neq0$, then
$u_0\neq0$, since otherwise the recursion forces $u=0$. Consequently all eigenvalues of $S_{x,d}$ are simple.

\begin{proposition}\label{prop:jacobiballs}
Let $d\ge2$ and $x>0$.
\begin{enumerate}[label=\textup{(\roman*)}]
\item The eigenvalues of $S_{x,d}$ are precisely the zeros of $\nu\mapsto\Phi(\nu,x)$, $\nu\in\C$. In particular, all zeros are real, simple and they form a decreasing sequence $\tilde\nu_1(x)>\tilde\nu_2(x)>...$ which tends to $-\infty$.
\item For all $\nu\in\R$,
\begin{equation}\label{eq:wronskiPhi}
J_\nu(x) \partial_\nu\Phi(\nu,x)-\Phi(\nu,x) \partial_\nu J_\nu(x)=J_\nu(x)^2+2\sum_{k=1}^{\infty}J_{\nu+k}(x)^2 .
\end{equation}
At any zero of $\nu\mapsto\Phi(\nu,x)$ it holds $J_\nu(x)\neq0$ and $\partial_\nu\Phi(\nu,x)\neq0$.
\item Extend $\tilde\nu_m$ at zero by
\begin{equation*}
\tilde\nu_1(0):=\frac{d-2}{2},\qquad\tilde\nu_m(0):=-(m-1)\quad\text{for }m\ge2 .
\end{equation*}
Then
$$|\tilde\nu_m(x)-\tilde\nu_m(x')|\le|x-x'|, \qquad x,x'\ge0,$$
for all $m\in\N$. Furthermore, each $\tilde\nu_m$ is real-analytic on $(0,\infty)$ with
\begin{equation}\label{eq:slopeballs}
\frac{d }{d x} \tilde\nu_m(x)=\frac{(x^2-\nu^2+(d-2)^2/4) J_\nu(x)^2}{x (J_\nu(x)^2+2\sum_{k=1}^{\infty}J_{\nu+k}(x)^2)}\Bigg|_{\nu=\tilde\nu_m(x)} .
\end{equation}
\end{enumerate}
\end{proposition}

\begin{proof}
The proof is parallel to the proof of Proposition~\ref{prop:jacobiB}, with $S_{x,d}$ and $\Phi(\nu,x)$ in place of $S_x$ and
$xJ_\nu'(x)$. We only indicate the changes.

(i) Let $u(\nu)$ be the vector from \eqref{eq:vnu}. Since its component with index $0$ is $\frac{1}{\sqrt2}J_\nu(x)$, equation \eqref{eq:jacobiB} implies
\begin{equation}\label{eq:jacobiPhi}
(S_{x,d}-\nu) u(\nu)=-\tfrac{1}{\sqrt2} \Phi(\nu,x) e_0,\qquad\nu\in\C .
\end{equation}
With \eqref{eq:jacobiPhi} in place of \eqref{eq:jacobiB}, the assertion follows as in the proof of Proposition~\ref{prop:jacobiB}\,(i).

(ii) Equation \eqref{eq:wronskiPhi} follows from the definition of $\Phi(\nu,x)$ and \eqref{eq:wronskiB}. At a zero of $\nu\mapsto\Phi(\nu,x)$ the left-hand side of \eqref{eq:wronskiPhi} reduces to $J_\nu(x)\partial_\nu\Phi(\nu,x)$ and the right-hand side is positive, so $J_\nu(x)\neq0$ and $\partial_\nu\Phi(\nu,x)\neq0$.

(iii) Since $S_{x,d}-S_{x',d}=(x-x')K$ and $\|K\|\le1$, the min-max principle gives the Lipschitz estimate. For the derivative formula, the entire function $F-\frac{d-2}{2}E$ takes the role of $F$ in the proof of Proposition~\ref{prop:jacobiB}~(iii). By \eqref{eq:FJ}, it satisfies
\[
F(\nu,x)-\frac{d-2}{2}E(\nu,x)=\Bigl(\frac x2\Bigr)^{-\nu}\Phi(\nu,x) \qquad\text{for }x>0,\ \nu\in\C ,
\]
and by (ii) its derivative with respect to $\nu$ does not vanish on its zero set in $\R\times(0,\infty)$. As in the proof of Proposition~\ref{prop:jacobiB}\,(iii), the implicit function theorem shows that $\tilde\nu_m$ is real-analytic with derivative $-\partial_x\Phi/\partial_\nu\Phi$. On the zero set of $\Phi$ we have $xJ_\nu'=\frac{d-2}{2}J_\nu$, hence
$\partial_x\Phi=(xJ_\nu')'-\frac{d-2}{2}J_\nu'=-\frac{x^2-\nu^2+(d-2)^2/4}{x}J_\nu$ by Bessel's equation \eqref{eq:besseleq}, and \eqref{eq:wronskiPhi} gives
$\partial_\nu\Phi=(J_\nu^2+2\sum_{k=1}^{\infty}J_{\nu+k}^2)/J_\nu$. Combining both partial derivatives of $\Phi$ proves \eqref{eq:slopeballs}.
\end{proof}

The following lemma is the counterpart of Lemma~\ref{lem:allowedB}.

\begin{lemma}\label{lem:allowedballs}
Let $d\ge2$, $l\in\N_0$ and $t>0$ with $\Phi(l+\frac{d-2}{2},t)=0$. Then
\[
t^2>\Bigl(l+\frac{d-2}{2}\Bigr)^2-\frac{(d-2)^2}{4}=l(l+d-2) .
\]
\end{lemma}

\begin{proof}
For $l=0$ this is trivial. Let $l\ge1$ and $g(r):=r^{-(d-2)/2}J_{l+(d-2)/2}(r)$. Then $g'(r)=r^{-d/2}\,\Phi(l+\frac{d-2}{2},r)$, so $g'(t)=0$, and Bessel's
equation gives
\[
(r^{d-1}g')'+(r^2-l(l+d-2))r^{d-3}g=0\qquad\text{on }(0,\infty).
\]
Moreover, $g(r)=O(r^l)$ and $rg'(r)=O(r^l)$ as $r\searrow0$. If $t^2\le l\,(l+d-2)$, then, as in the proof of Lemma~\ref{lem:allowedB}, multiplication by $g$ and integration
by parts give
\[
\int_a^tr^{d-1}g'(r)^2\,\dd r\le-a^{d-1}g'(a)\,g(a)\longrightarrow0\qquad\text{as }a\searrow0 ,
\]
so that $g'=0$ on $(0,t]$. This is impossible, since $g$ is a real-analytic function on $(0,\infty)$ which is not constant.
\end{proof}

\begin{proof}[Proof of Theorem~\ref{thm:ballsN}]
The assertions on the zeros of $\nu\mapsto xJ_\nu'(x)-\frac{d-2}{2}J_\nu(x)$ are contained in Proposition~\ref{prop:jacobiballs}\,(i). It remains to prove \eqref{eq:ballsN}.

Let $m\in\N$, $l\in\N_0$ and $t>0$ with $\tilde\nu_m(t)=l+\frac{d-2}{2}$. Then $\Phi(l+\frac{d-2}{2},t)=0$, hence
$t^2-\bigl(l+\frac{d-2}{2}\bigr)^2+\frac{(d-2)^2}{4}>0$ by Lemma~\ref{lem:allowedballs} and $J_{l+(d-2)/2}(t)\neq0$ by Proposition~\ref{prop:jacobiballs}\,(ii), so that $\frac{d }{d x}\tilde\nu_m(t)>0$ by Proposition~\ref{prop:jacobiballs}\,(iii).  Thus, Lemma~\ref{lem:crossing} applies to $b=\tilde\nu_m$ and to each of the levels $k=l+\frac{d-2}{2}$, $l\in\N_0$. Let
$R>0$, $\mu>0$ and $x=R\sqrt\mu$. By the description of the eigenvalues of $-\Delta_{B_R^d}^N$ given above,
\begin{align} \label{eq:Nballs1}
    N_<(\mu,-\Delta^N_{B_R^d})=1+\sum_{l=0}^\infty\kappa_{d,l}\,\#\{t\in(0,x):\Phi(l+\tfrac{d-2}{2},t)=0\} .
\end{align}
By Proposition~\ref{prop:jacobiballs}\,(i), for $t>0$ we have $\Phi(l+\frac{d-2}{2},t)=0$ if and only if $\tilde\nu_m(t)=l+\frac{d-2}{2}$ for some $m\in\N$, which is then unique, and by
Lemma~\ref{lem:crossing}\,(i) each function $\tilde\nu_m$ attains the value $l+\frac{d-2}{2}$ at most once. Hence the number of zeros of
$\Phi(l+\frac{d-2}{2},\cdot)$ in $(0,x)$ is the number of indices $m$ for which $\tilde\nu_m$ attains the value $l+\frac{d-2}{2}$ in $(0,x)$. If
$m\ge2$, then $\tilde\nu_m(0)<\frac{d-2}{2}\le l+\frac{d-2}{2}$, and by Lemma~\ref{lem:crossing}\,(iii) this is the
case if and only if $\tilde\nu_m(x)>l+\frac{d-2}{2}$. If $m=1$, the same holds for $l\ge1$, but not for $l=0$, since $\tilde\nu_1(x)>\frac{d-2}{2}$ for any $x\in(0,\infty)$. Indeed, the largest eigenvalue of $S_{x,d}$ is $\tilde\nu_1(x)$ and hence by the variational principle $\tilde\nu_1(x)\ge\langle S_{x,d}e_0,e_0\rangle=\frac{d-2}{2}$. As in the proof of Proposition~\ref{prop:crossB}\,(ii), equality would imply that
$e_0$ is an eigenvector of $S_{x,d}$, which is not the case since $S_{x,d}e_0=\frac{d-2}{2}e_0+\frac{x}{\sqrt2}e_1$.

As $\kappa_{d,0}=1$ and $\tilde\nu_1(x)>\frac{d-2}{2}$, the additional summand $1$ in \eqref{eq:Nballs1} accounts
for the missing term with $m=1$ and $l=0$, and we arrive at
\[
N_<(\mu,-\Delta^N_{B_R^d})=\sum_{m=1}^\infty\ \sum_{\substack{l\in\N_0:\\ l+(d-2)/2<\tilde\nu_m(x)}}\kappa_{d,l}
=\sum_{m:\,\tilde\nu_m(x)>(d-2)/2}A_d\Bigl(\bigl\lceil\tilde\nu_m(x)-\tfrac{d-2}{2}\bigr\rceil-1\Bigr),
\]
because the integers $l\ge0$ with $l<\tilde\nu_m(x)-\frac{d-2}{2}$ are $0,1,...,\lceil\tilde\nu_m(x)-\frac{d-2}{2}\rceil-1$.
\end{proof}

\section*{AI usage declaration}
The author acknowledges the use of Claude Fable 5.2 for discussions on mathematical reasoning, creating proof drafts, and for reviewing and editing the text. All AI-assisted arguments were independently checked by the author, who takes full responsibility for the content of the article.

\end{document}